\documentclass[11pt,reqno]{amsart}
\usepackage[T1]{fontenc}
\usepackage{lmodern,amsmath,amssymb,mathtools,mathrsfs}
\usepackage[a4paper,margin=28mm]{geometry}
\usepackage{xcolor}
\usepackage{microtype}
\usepackage[colorlinks=true,allcolors=blue!55!black]{hyperref}
\numberwithin{equation}{section}
\newtheorem{theorem}{Theorem}[section]
\newtheorem{proposition}[theorem]{Proposition}
\newtheorem{lemma}[theorem]{Lemma}
\newtheorem{corollary}[theorem]{Corollary}
\theoremstyle{remark}
\newtheorem{remark}[theorem]{Remark}
\newcommand{\R}{\mathbb R}
\newcommand{\C}{\mathbb C}
\newcommand{\Z}{\mathbb Z}
\newcommand{\T}{\mathbb T}
\newcommand{\ip}[2]{\langle #1,#2\rangle}
\DeclareMathOperator{\diag}{diag}
\DeclareMathOperator{\sgn}{sgn}
\makeatletter
\@namedef{subjclassname@2020}{2020 Mathematics Subject Classification}
\makeatother

\title[Spatially quasiperiodic deep-water waves]{Spatially quasiperiodic gravity--capillary travelling waves in infinite depth}
\author{Bing He}
\address{School of Mathematics, Guangdong University of Education, Guangzhou 510303, China}
\author{Huasong Xiao}
\author{Junfei Cao}
\email{jfcaomath@163.com}
\thanks{Corresponding author: Junfei Cao.}
\thanks{This work was supported by the National Natural Science Foundation of China (Grant Nos.\ 12471176 and 12071491).}
\date{}
\subjclass[2020]{76B15, 35Q35}
\keywords{Gravity--capillary water waves, spatial quasiperiodicity, travelling waves, small divisors, computer-assisted proof}
\hypersetup{
  pdfauthor={Bing He, Huasong Xiao, Junfei Cao},
  pdftitle={Spatially quasiperiodic gravity-capillary travelling waves in infinite depth},
  pdfsubject={Two-frequency gravity-capillary waves and Berti's space-quasiperiodicity question in infinite depth},
  pdfkeywords={gravity-capillary water waves, spatial quasiperiodicity, travelling waves, small divisors, computer-assisted proof}
}

\begin{document}
\begin{abstract}
We construct a two-parameter analytic family of exact travelling
waves for the two-dimensional irrotational gravity--capillary
Euler equations in infinite depth. The two conformal amplitudes
are independently prescribed. When both are real and nonzero,
the physical free surface retains the incommensurate wave numbers
\(1\) and \(\sqrt2\), and the wave is quasiperiodic in space and
time. Both amplitudes can be nonzero at the fixed resonant
surface tension. This gives an affirmative answer to Berti's
question \(P_{1,2}\) for this infinite-depth problem. We use
angle derivatives of the profile to factor the near-resonant
Schur complement. The modified linearization on the complement
of the carrier modes can be inverted on the full Fourier lattice
with finite loss of analytic width. The residual bounds the
term removed from the linearization. A separate interval proof
certifies an exact wave at prescribed amplitudes outside the
explicit small-amplitude range.
\end{abstract}
\maketitle

\setlength{\abovedisplayskip}{4.25pt plus 2pt minus 1pt}
\setlength{\belowdisplayskip}{\abovedisplayskip}
\setlength{\belowdisplayshortskip}{2.25pt plus 1pt minus 0.75pt}

\section{Introduction}\label{sec:introduction}

Can the full water-wave equations support a genuinely spatially
quasiperiodic wave whose evolution is periodic or quasiperiodic
in time? Berti poses this existence question in his ICM survey
\cite[\S1.4, problem \(P_{1,2}\)]{berti}. Iooss and Kirchg\"assner
had already obtained such travelling profiles in finite depth at
small surface tension \cite[Theorem~5.1]{ik}. In infinite depth,
Wilkening and Zhao computed spatially quasiperiodic
gravity--capillary travelling waves of the fully nonlinear
equations \cite[\S4.1]{wz21}. We prove that exact waves of this
kind exist in infinite depth, including a family at a fixed
surface tension.

At unit density, with gravity \(g>0\) and surface tension
\(\kappa\), the squared phase speed of a linear mode of wave
number \(k>0\) is \(g/k+\kappa k\). The modes \(1\) and \(\sqrt2\)
have the same phase speed at the resonant tension
\(\kappa_0=g/\sqrt2\). They are the two carriers in our
construction. The conformal surface height \(\eta\) is a
function of two \(2\pi\)-periodic angles with zero angular mean.
The amplitudes \(A,B\) are its cosine coefficients at the two
carriers. The speed is \(c\), and \(b\) is the Bernoulli constant
in the conformal equation.

\begin{theorem}
\label{thm:main}
For each \(g>0\), the height \(\eta\) and the parameters \(b,\kappa\)
depend holomorphically on the independently prescribed amplitudes
on \(|A|,|B|<2^{-54}\). On \(A=0\) the height is independent of
the first angle, and on \(B=0\) it is independent of the second.

For real \(A,B\) with \(AB\ne0\), this family gives exact
Euler travelling waves for all time with nonzero speed and
velocity tending uniformly to zero at depth. The physical free
surface has nonzero Fourier--Bohr coefficients at wave numbers
\(1,\sqrt2\) and has no nonzero spatial period. The height and surface
potential form a time-quasiperiodic orbit with frequencies
\((-c,-c\sqrt2)\).
There is a real-analytic mixed branch at the fixed tension
\(\kappa=\kappa_0\).
\end{theorem}

\begin{theorem}
\label{thm:posterior}
At unit gravity there is an exact real-analytic gravity--capillary
Euler travelling wave with conformal amplitudes \(A=1/800\)
and \(B=9/10000\). Its physical free surface is a graph.
Its even profile has strictly positive Fourier--Bohr coefficients
at \(1,\sqrt2\).
It is quasiperiodic in space and time as in
Theorem~\ref{thm:main}. The error relative to the trial state
\((\eta_{12},p_{12})\) of Section~\ref{sec:posterior-center}
is bounded in \eqref{eq:post-final-correction}. The physical
parameters and carrier coefficients lie in
\eqref{eq:post-physical-values} and \eqref{eq:post-physical-carriers}.
\end{theorem}

Theorem~\ref{thm:main} gives the deep-water gravity--capillary
answer to \(P_{1,2}\). Along the mixed branch, both \(g\) and
\(\kappa\) are fixed and the speed varies.
Section~\ref{sec:reconstruction} bounds the physical Fourier
coefficients and proves time quasiperiodicity in the supremum
norms of the surface state and its spatial derivatives through
any fixed order. Corollary~\ref{cor:physical-amplitudes} shows
that the two physical cosine coefficients can also be prescribed
independently.

The amplitudes in Theorem~\ref{thm:posterior} lie outside
the explicit bidisc of Theorem~\ref{thm:main}.
The proof bounds the residual of a numerical approximation
and constructs an auxiliary inverse on the full Fourier
lattice for nearby trial profiles.

\subsection{Relation to previous work}\label{sec:related-work}

The finite-depth theorem of Iooss and Kirchg\"assner
\cite[Theorem~5.1]{ik} gives reversible quasiperiodic travelling
waves for the full equations. It continues invariant tori from a
reversible normal form under a Diophantine condition on the
rotation number and a nondegeneracy condition on the frequency
map. Here the infinite-depth problem is solved at the prescribed
ratio \(1:\sqrt2\). The independent amplitudes range over a
bidisc, with analytic continuation to both periodic axes.

Wilkening and Zhao \cite{wz21,wzgraph} developed the conformal
formulation and the recovery of physical coordinates for
quasiperiodic waves. Their computed two-amplitude family at
wave-number ratio \(1/\sqrt2\) uses the same pair of carriers after
rescaling and interchange. The low-order coefficients used here
are a specialization of the expansion in \cite[\S3]{wzfinite}.
The existence proof supplies convergence on the full Fourier
lattice for this fixed ratio. Their computations of secondary
bifurcations use Bloch fibers of the steady linearization
\cite{wz23}. Section~\ref{sec:secondary} identifies the simple
eigenvalue crossings of the steady Bloch Hessian reached by
our family on its periodic axes.

Bridges and Dias \cite{bd} studied quasiperiodic waves through
weakly nonlinear approximations. Groves and Mielke \cite{gm}
treated longitudinal quasiperiodicity in a three-dimensional
finite-depth fluid with a periodic transverse direction. Luo
and Yin \cite{luoyin} considered almost-periodic gravity waves
with constant vorticity over a flat bed, with a nonperiodic
example in the preprint \cite[\S4]{luoyinpreprint}. For
spatially quasiperiodic data, Nicholls, Wilkening and Zhao
\cite{nwz} proved analyticity of the Dirichlet--Neumann
operator, and Ifrim, Wilkening and Zhao \cite{iwz} proved
local well-posedness for the deep-water pure-gravity initial
value problem.

For spatially periodic water waves, time-quasiperiodic standing
waves are constructed in \cite{bmstanding,bbhm}, and
time-quasiperiodic travelling waves in \cite{bfmcap,bfmgrav,fg}.
Variational bifurcation of periodic gravity--capillary Stokes
waves is studied in \cite{bbmm}. The Bloch analysis in \cite{bmv}
concerns stability of the time evolution at a periodic wave.

\subsection{Small divisors at a trial profile}

The two wave numbers generate a dense set of frequencies.
Even after the carrier modes are removed, infinitely many
frequencies approach resonance. The flat linearization thus
has arbitrarily small multipliers, and the linearization at a
nonflat profile couples the corresponding modes.

Let \(G\) be the projected variational gradient and
\(\mathcal A\) the Hessian before projection, at fixed
\(b,\kappa\). Translation invariance gives
\(\mathcal A\,\partial_{\theta_i}\eta=\partial_{\theta_i}G\)
for each angle \(\theta_i\).
At a solution, the phase derivatives are in the kernel of
\(\mathcal A\). At a trial profile, their images are determined
by the residual. We eliminate the modes away from resonance
and express the Schur complement in a basis that uses shifted
copies of these derivatives. After separating the residual
terms, we factor out the signed distance to resonance in the
phase rows and columns. For different offsets, the larger of
the two absolute detunings is at least half the absolute
difference of the offset frequencies. For the same offset, reflection
eliminates the linear term in the detuning.

The matrix after division is invertible at the original
analytic width. Each small divisor contributes one inverse
power of the decrease in strip width to the estimate.
Two more angular derivatives require two additional powers.
The omitted linear term
is bounded by the residual times the size of the Newton
correction, so its contribution to the next residual is
quadratic. Each phase derivative can be divided by the
corresponding amplitude and extended holomorphically across
the axis where that amplitude vanishes. The estimates thus
apply uniformly as either amplitude tends to zero.

\section{Steady equations and analytic spaces}\label{sec:formulation}

We take unit fluid density and horizontal coordinate \(x\in\R\).
Put \(r=\sqrt2\) and \(K=(1,r)\). Let
\(\theta=(\theta_1,\theta_2)\in\T^2\), where
\(\T=\R/(2\pi\Z)\), and write
\(f(\theta)=\sum_{\ell\in\Z^2}\widehat f_\ell e^{i\ell\cdot\theta}\)
for the signed Fourier expansion. The index vectors
\(e_1=(1,0)\) and \(e_2=(0,1)\) label the carriers.
The restriction of a mode to the line of direction \(K\)
has wave number \(q_\ell=K\cdot\ell\). The derivative
\(D=K\cdot\nabla_\theta\) has Fourier symbol \(iq_\ell\),
and \(\Lambda=|D|\) has symbol \(|q_\ell|\).
The directional Hilbert transform \(H\) has symbol
\(-i\sgn(q_\ell)\), zero at the mean, so \(HD=\Lambda\).
For \(\ell\ne0\), the product
\(q_\ell(\ell_1-r\ell_2)=\ell_1^2-2\ell_2^2\)
is a nonzero integer, and \(|\ell_1-r\ell_2|\le r|\ell|_1\).
Consequently
\begin{equation}\label{eq:diophantine}
 |q_\ell|\ge \frac{1}{r|\ell|_1},\ %
 |\ell|_1=|\ell_1|+|\ell_2|,\ \ell\ne0 ,
\end{equation}
We use \(\langle f\rangle=(2\pi)^{-2}\int_{\T^2} f\) and let
\(P_0f=f-\langle f\rangle\). Our complex inner product is
\(\ip{f}{h}=\langle\overline f h\rangle\); all variational derivatives
are taken first for real profiles with this normalization.

Let \(\eta\) be the height with zero conformal mean.
The horizontal and vertical components of the derivative
of the conformal boundary map are \(u\) and \(v\), respectively
(see Section~\ref{sec:reconstruction}). Their squared length
is \(J\), and the signed curvature is \(\mathcal K\). Thus
\[
 u=1+\Lambda\eta,\; v=D\eta,\; J=u^2+v^2,\;
 \mathcal K=\frac{uDv-vDu}{J^{3/2}} .
\]
Let \(c\) be the wave speed. The travelling-wave Bernoulli
expression and its mean-zero form are
\begin{equation}\label{eq:bernoulli}
 \mathcal R(\eta;C,\kappa)=\frac{C}{2J}+g\eta-\kappa\mathcal K,
 \ F(\eta;C,\kappa)=P_0\mathcal R(\eta;C,\kappa),
 \ C=c^2 .
\end{equation}
The equation \(F=0\) says that \(\mathcal R\) is constant on
the conformal surface. We denote its value by \(b\). The vertical
translation in Section~\ref{sec:reconstruction} sets the constant
in the laboratory-frame Bernoulli law to zero.

The steady Bernoulli equation at a constant level uses the
quasiperiodic conformal formulation of
\cite[\S2]{wz21}; see also \cite{wzgraph}. At the flat resonance the two positive roots occur at the
prescribed wave numbers.
The resonant tension and the corresponding squared speed are
\begin{equation*} \kappa_0=\frac{g}{r},\; C_0=g(1+1/r).
\end{equation*}
On mean-zero profiles the flat linearization has multiplier
\(m_0(q)=\kappa_0(|q|-1)(|q|-r)\), the specialization
of the deep-water symbol in \cite[Eq.~(5.1)]{wzfinite}.

\subsection{A variational equation on the torus}

We use the torus version of the periodic conformal functional of
Buffoni, Dancer and Toland \cite[\S2.2, Eq.~(2.18)]{bdt},
in the mean-zero conformal gauge. The energy and momentum on
the angle torus are given in \cite[Eqs.~(2.34) and (4.3)]{wz21}.
Write \(p=(b,\kappa)\), where \(b\) is the Bernoulli
parameter, and use \(|p|_1=|b|+|\kappa|\) for parameter pairs.
Take the gradient with respect to the full height variable
before projecting off its mean. The functional and projected
gradient are
\begin{equation}\label{eq:energy}
 \mathcal V_{b,\kappa}(\eta)
 =\frac g2\langle\eta^2(1+\Lambda\eta)\rangle
 +\kappa\langle\sqrt J\rangle-b\langle\eta\Lambda\eta\rangle ,
 \ %
 G(\eta,p)=P_0\nabla\mathcal V_{b,\kappa}(\eta).
\end{equation}
We take the branch of \(\sqrt J\) positive at the flat profile.
Set \(W f=u f+H(v f)\). In the Wiener norms introduced below,
the operator norm of \(W-I\) is bounded by the sum of the norms
of \(\Lambda\eta\) and \(D\eta\) in the same space.
For small \(\eta\) the Neumann series makes \(W\) invertible.
The identity
\begin{equation}\label{eq:equivalence}
 W(\mathcal R-b)=\frac C2-b+\nabla\mathcal V_{b,\kappa}(\eta)
\end{equation}
holds before any mode is projected out. To verify it, \(u+iv\) has
constant term one and only negative nonconstant \(q\)-frequencies.
Its reciprocal has the same property by the geometric series in
the Wiener algebra. The relation between the real and imaginary
parts of this reciprocal gives \(W(J^{-1})=1\).
The gravity term in the gradient is \(gW\eta\) because
\(H(\eta D\eta)=\tfrac12\Lambda(\eta^2)\).
For the surface term,
\[
 D(u/\sqrt J)=-v\mathcal K,\; D(v/\sqrt J)=u\mathcal K,
\]
so its gradient is
\(\kappa[\Lambda(u/\sqrt J)-D(v/\sqrt J)]=-\kappa W\mathcal K\).
Finally \(W1=1+2\Lambda\eta\). These identities give
\eqref{eq:equivalence}. At mean zero,
\(\langle\nabla\mathcal V_{b,\kappa}(\eta)\rangle
=g\langle\eta\Lambda\eta\rangle\).
Consequently an exact zero of \(G\) gives \(\mathcal R=b\) with
\begin{equation}\label{eq:speed}
 C=2b-2g\langle\eta\Lambda\eta\rangle .
\end{equation}
Conversely, \(\mathcal R=b\) implies \(G=0\) and
\eqref{eq:speed}. At the flat resonance the variational
parameter is \(p_0=(b_0,\kappa_0)\) with \(b_0=C_0/2\).

The Hessian \(\mathcal A=\mathcal V_{b,\kappa}''(\eta)\) is taken
with both parameters fixed. Differentiating the torus translation
identity gives
\begin{equation}\label{eq:covariance}
 \mathcal A\partial_{\theta_i}\eta=\partial_{\theta_i}G(\eta,p).
\end{equation}
The differentiation of the mean of the gradient on the right is
zero in \(\theta\). This identity supplies the phase residuals
throughout the iteration.

\subsection{Spaces and projections}

Let \(\rho\ge0\) be the angular strip width and \(j\ge0\)
the order of its algebraic Fourier weight. Set
\(\langle q\rangle=(1+|q|^2)^{1/2}\) and define
\[
 \|f\|_{Y_\rho^j}
  =\sum_{\ell\in\Z^2}e^{\rho|\ell|_1}(1+|\ell|_1)^j|\widehat f_\ell|,
 \ %
 \|f\|_{X_\rho^j}=\|(1-D^2)f\|_{Y_\rho^j}.
\]
The graph norm \(X_\rho^j\) contains two derivatives in direction
\(K\). Write \(\mathcal W_\rho^j\) for the space whose norm is
the \(Y_\rho^j\) sum with the additional factor \(1+|q_\ell|\).
The weights of \(Y_\rho^j\) and \(\mathcal W_\rho^j\) are
submultiplicative, so these are Banach algebras. The gradient formula
from \eqref{eq:equivalence} shows that \(G\) is analytic near the
flat state as a map \(X_\rho^j\times\C^2\to Y_\rho^j\).
For example, applying the outer \(D\) or \(\Lambda\) to the
surface term is bounded from \(\mathcal W_\rho^j\) to
\(Y_\rho^j\). The first derivatives belong to \(\mathcal W_\rho^j\)
by the graph norm of the profile. The algebra bounds and the
convergent power series in \(J-1\) give the required estimates. Here and below, analytic maps of the real
profile are understood by their local complexifications.

\(Q\) deletes the mean and the four indices \(\pm e_1,\pm e_2\).
We construct profiles real and invariant under
\(\theta\mapsto-\theta\). In this subspace let \(P_{\rm c}\)
project onto the two cosine carriers, so \(Q=P_0-P_{\rm c}\).
We use cosine coefficients for coordinates in \(P_{\rm c}\);
they are twice the signed Fourier coefficients.
The factorization is proved on complex Fourier coordinates
and preserves the real-even subspace.

\section{Phase factorization of the linearized equation}
\label{sec:phase-factorization}

We work with the Wiener spaces of Section~\ref{sec:formulation}
and the Hessian \(\mathcal A\) at a trial profile, with the
parameters held fixed. We write \((f,w)=\ip{f}{w}\).
The adjoint \(^{*}\) refers to the unweighted Fourier pairing,
with the Euclidean pairing on the four coordinates of each offset. Assume that \(\eta\) is real, mean zero, and
even under simultaneous reversal of the two angles. Its cosine
coefficients at \(e_1,e_2\) are denoted by \(a_1,a_2\). For
\(a_1a_2\ne0\), set
\begin{gather}
 \epsilon=\min(|a_1|,|a_2|),\ %
 \psi_i=-\frac{\sqrt2}{a_i}\partial_{\theta_i}\eta,\ %
 \psi_i^0=\sqrt2\sin\theta_i,                                      \notag\\
 \mu=|p-p_0|_1+\|\eta\|_{X_\rho^2}
          +\sum_{i=1}^2\|\psi_i-\psi_i^0\|_{X_\rho^1}.
                                                                    \label{eq:phase-smallness}
\end{gather}
Here \(\epsilon\) is the smaller absolute carrier amplitude
and \(\mu\) measures departure from the flat profile and its
phase vectors. The \(\psi_i\) are normalized angle derivatives
of the profile. They are real, odd, and mean zero.

Choose a detuning cutoff \(0<\delta<(r-1)/2\), so that the
open intervals of radius \(\delta\) about \(\pm1,\pm r\)
are disjoint. On the range of \(Q\), let \(P_{\mathrm n}\) project
onto the indices with physical frequency in those intervals, and
let \(P_{\mathrm f}=Q-P_{\mathrm n}\). Set
\[
 \mathcal J_\delta=\{h\in\mathbb Z^2:0<|q_h|<\delta\},
 \ \tau_h=q_h .
\]
Each near index has a unique representation \(h\pm e_i\) with
\(h\in\mathcal J_\delta\), and all four indices occur for each such
\(h\). This labels the near space by four coordinates per offset.
For an offset vector \(x_h\) ordered by its two amplitude
and two phase coordinates, define
\[
 (\mathcal D x)_h
   =\operatorname{diag}(I_2,\tau_h I_2)x_h ,
\]
where \(I_2\) is the two-dimensional identity matrix.
Thus \(\mathcal D\) multiplies the phase coordinates at \(h\)
by \(\tau_h\) and leaves the amplitude coordinates unchanged.

For a matrix \(\mathsf B\) whose rows and columns carry
lattice labels \(l(\alpha),l(\beta)\), put
\begin{align}
 \|\mathsf B\|_{\mathscr M_\rho^j}
 &=
 \max\left\{
   \sup_\alpha\sum_\beta w_{\alpha\beta}|\mathsf B_{\alpha\beta}|,
   \sup_\beta\sum_\alpha w_{\alpha\beta}|\mathsf B_{\alpha\beta}|
 \right\},\notag\\
 w_{\alpha\beta}
   &=e^{\rho|l(\alpha)-l(\beta)|_1}
     (1+|l(\alpha)-l(\beta)|_1)^j .
\label{eq:phase-matrix-norm}
\end{align}
We use the Fourier index itself as the label for a Fourier
coordinate and \(h\) as the label for a coordinate at offset \(h\).
Finite shifts of these labels give equivalent norms, uniformly for
\(\rho\) in a bounded interval.

\begin{theorem}
\label{thm:y-offshell-phase}
Fix \(g>0\) and an upper bound for \(\rho\). For a sufficiently small fixed
\(\delta\) and sufficiently small \(\mu\), the far block
\(D_{\mathrm f}=P_{\mathrm f}\mathcal A P_{\mathrm f}\) has an inverse
from \(P_{\rm f}Y_\rho^0\) to \(P_{\rm f}X_\rho^0\).
Let \(S\) denote the Schur complement of this block in
\(Q\mathcal A Q\). Let \(T\) map amplitude and phase coordinates
at the offsets to the near Fourier space, by projecting the
shifted cosines and normalized phase vectors onto that space.
Then there are Hermitian matrices \(M,E\) such that
\begin{equation}\label{eq:y-offshell-factor}
 T^* S T=\mathcal D M\mathcal D+E,\ %
 \|M-M^0\|_{\mathscr M_\rho^0}\le C_\delta\mu,\ %
 \|E\|_{\mathscr M_\rho^0}
       \le C_\delta\epsilon^{-1}\|G\|_{Y_\rho^1}.
\end{equation}
The reference \(M^0\) is block diagonal in the offsets. It preserves
the pair of amplitude and phase coordinates associated with each
carrier. In that pair, its matrix at \(t=\tau_h\) is
\begin{equation}\label{eq:y-phase-flat}
 M_i^0(t)=
 \begin{pmatrix}
    \kappa_0t^2&-i d_i\\
    i d_i&\kappa_0
 \end{pmatrix},
 \ %
 d_i=-C_0+2\kappa_0 q_{e_i},
 \ %
 |d_i|=\kappa_0(\sqrt2-1).
\end{equation}
The norms of \(T,T^*\), their inverses, and \(M^{-1}\) are
uniformly bounded in \(\mathscr M_\rho^0\).

Define \(\widetilde{\mathcal A}\) on the range of \(Q\) by
subtracting \(T^{-*}ET^{-1}\) from the near block of \(Q\mathcal A Q\),
where \(T^{-*}=(T^*)^{-1}\), and retaining the other three blocks.
The operator preserves the real even subspace.
For \(0\le\rho'<\rho\) and \(f\in QY_\rho^0\), the equation
\(\widetilde{\mathcal A}u=f\) has a unique solution in the directional
graph space at width \(\rho'\), and
\begin{align}
 &\|\widetilde{\mathcal A}^{-1}f\|_{X_{\rho'}^0}
 \le C_\delta\bigl(1+(\rho-\rho')^{-2}\bigr)\|f\|_{Y_\rho^0},
 \notag\\
 &\|\widetilde{\mathcal A}^{-1}f\|_{X_{\rho'}^2}
 \le C_\delta\bigl(1+(\rho-\rho')^{-4}\bigr)\|f\|_{Y_\rho^0},
 \notag\\
 &\|\widetilde{\mathcal A}-Q\mathcal A Q\|_{QX_\rho^0\to QY_\rho^0}
 \le C_\delta\epsilon^{-1}\|G\|_{Y_\rho^1}.
 \label{eq:y-offshell-inverses}
\end{align}
When \(G=0\), the auxiliary operator equals \(Q\mathcal A Q\).
At positive analytic width the inverse is also bounded on
complementary data from \(QH^{s+2}(\T^2)\) to the directional
graph space \(\{u=Qu:(1-D^2)u\in H^s(\T^2)\}\), for each
fixed angular Sobolev exponent \(s\).
\end{theorem}

\begin{proof}
\emph{Matrix envelopes and the far block.}
The weight in \eqref{eq:phase-matrix-norm} is submultiplicative
along an intermediate index. As a result,
\(\|\mathsf B_1\mathsf B_2\|_{\mathscr M_\rho^j}\le
\|\mathsf B_1\|_{\mathscr M_\rho^j}\|\mathsf B_2\|_{\mathscr M_\rho^j}\).
They bound operators on the angular Wiener space with weight
\(w(\ell)=e^{\rho|\ell|_1}(1+|\ell|_1)^j\),
since \(w(l(\alpha))/w(l(\beta))\le w_{\alpha\beta}\).
They also bound operators on unweighted \(\ell^2\) by the Schur
test. We use the directional graph weight in these estimates by
dividing the columns of an operator out of the graph space by
\(\langle q_k\rangle^2\), and multiplying the rows of an operator
into that space by the same weight. The intermediate graph
weights cancel in products.

Let \(\mathsf U_h f=e^{ih\cdot\theta}f\). Define \(\mathcal A_t\)
by replacing \(D,\Lambda\) on the perturbations in the Hessian
form by \(D_t=D+it,\ \Lambda_t(\ell)=|q_\ell+t|\).
The profile and its coefficients remain fixed. For real \(t\),
\begin{align}
 (f,\mathcal A_t w)
 ={}&g\langle u\bar f w+\eta\bar f\Lambda_t w
                  +\eta\,\overline{\Lambda_t f}\,w\rangle
         -2b\langle\bar f\Lambda_t w\rangle
 \notag\\
 &+\kappa\left\langle J^{-3/2}
       \overline{(uD_tf-v\Lambda_tf)}
                 (uD_tw-v\Lambda_tw)\right\rangle ,
 \ u=1+\Lambda\eta,\; v=D\eta .
 \label{eq:y-shifted-form}
\end{align}
In particular, \(\mathcal A_0=\mathcal A\) and
\(\mathcal A\mathsf U_h=\mathsf U_h\mathcal A_{\tau_h}\).

We record a common envelope estimate at the width \(\rho\).
There are nonnegative sequences \(a,a_{\mathrm{diff}}\) with
\(\|a\|_{Y_\rho^1}\le C\) and
\(\|a_{\mathrm{diff}}\|_{Y_\rho^1}\le C\mu\) such that, for
\(0<|t|\le\delta\),
\begin{equation}\label{eq:phase-envelope}
 |(\mathcal A_t)_{\ell k}|
 +\frac{|(\mathcal A_t-\mathcal A_0)_{\ell k}|}{|t|}
 \le a_{\ell-k}\langle q_k\rangle^2 .
\end{equation}
Replacing \(\mathcal A_t\) by \(\mathcal A_t-\mathcal A_t^0\),
where \(\mathcal A_t^0\) is the shifted Hessian at \((0,p_0)\),
gives the estimate with \(a_{\mathrm{diff}}\). At \(t=0\) the undivided estimate
follows by continuity. Lemma~\ref{lem:matrix-envelope-verification}
gives the coefficient-by-coefficient bound and the two
weighted matrix sums.

The flat Hessian is the diagonal multiplier with symbol
\(m_0(q)=g-C_0|q|+\kappa_0 q^2\).
On the far set the factorization by its four simple signed roots
gives \(|m_0(q_\ell)|\ge c\delta\langle q_\ell\rangle^2\).
This estimate follows on bounded physical frequencies from the
separation of the roots, and at large physical frequencies from
quadratic growth. The flat far inverse thus has graph norm at
most \(C/\delta\) in \(\mathscr M_\rho^0\).
The difference estimate in \eqref{eq:phase-envelope} and the
Neumann series give the same bound, with a larger constant, for
\(D_{\mathrm f}^{-1}\) when \(\mu\) is sufficiently small.
On unweighted \(\ell^2\) the inverse maps into the directional
graph domain. It is symmetric there: for \(u=D_{\mathrm f}^{-1}f\)
and \(v=D_{\mathrm f}^{-1}h\), the symmetry of the Hessian on
the graph domain gives \((u,h)=(u,D_{\mathrm f}v)
=(D_{\mathrm f}u,v)=(f,v)\). The graph-domain identity
follows by approximation by finitely supported Fourier sequences.

\emph{Displaced phase vectors.}
Writing \(x^{\rm a}_{h,i},x^{\rm p}_{h,i}\) for the amplitude
and phase coordinates of \(x_h\), define the unprojected map by
\[
 \widehat\Phi x=\sum_{h\in\mathcal J_\delta}\sum_{i=1}^2
 \mathsf U_h\bigl(x^{\rm a}_{h,i}\sqrt2\cos\theta_i+
                  x^{\rm p}_{h,i}\psi_i\bigr).
\]
Translating the gradient in either angle
commutes with its evaluation. Differentiating this covariance
identity and using \(P_0\) to discard the constant gives
\begin{equation*} r_i:=\mathcal A\psi_i
     =-\frac{\sqrt2}{a_i}\partial_{\theta_i}G .
\end{equation*}
Let \(R\) have columns zero on the amplitudes and
\(\mathsf U_h r_i\) on the phases. Then
\[
 \|R\|_{\mathscr M_\rho^0}
 \le C\epsilon^{-1}\|G\|_{Y_\rho^1}.
\]
This norm is also \(O(\mu)\) by comparison with
\(\mathcal A^{\mathrm{flat}}\psi_i^0=0\).
Define the matrix \(L\) by the amplitude columns
\(\mathcal A\mathsf U_h(\sqrt2\cos\theta_i)\)
and the phase columns
\(\mathsf U_h(\mathcal A_{\tau_h}-\mathcal A_0)\psi_i/\tau_h\).
Then
\begin{equation}\label{eq:phase-columns}
 \mathcal A\widehat\Phi=L\mathcal D+R .
\end{equation}
The common envelopes bound both \(L\) and its flat counterpart
at width \(\rho\), and bound their difference by \(C\mu\).
For example a phase column has an envelope in \(l-h\) obtained
by convoluting the envelope in \eqref{eq:phase-envelope}
with \(\langle q\rangle^2|\widehat\psi_i|\).
The output graph norm of \(\widehat\Phi\) is also uniformly
bounded at the same width. Indeed, for a translated column,
\(\langle q_l\rangle^2\le2(1+\delta^2)\langle q_{l-h}\rangle^2\).
The unshifted columns are in \(X_\rho^1\), so summation of
their graph-weighted displacement envelopes bounds both matrix sums.
The flat columns of \(L\) are supported entirely in the near set.

\emph{The divided phase block.}
We first factor the unprojected matrix
\(\widehat\Phi^*\mathcal A\widehat\Phi\).
In the amplitude block we retain the original entries.
The block from phase to amplitude is the sum of an entry with
the column factor \(\tau_k\) and a residual entry, by
\eqref{eq:phase-columns}. The adjoint gives the reverse block.

For two distinct offsets \(h,k\), consider a phase entry
\[
 H_{ij}(h,k)=(\mathsf U_h\psi_i,\mathcal A\mathsf U_k\psi_j).
\]
If \(|\tau_k|<|\tau_h|\), subtract from it
\((\mathsf U_h\psi_i,\mathsf U_k r_j)\).
The remaining entry is
\[
 (\mathsf U_h\psi_i,\,
      \mathsf U_k(\mathcal A_{\tau_k}-\mathcal A_0)\psi_j).
\]
If \(|\tau_h|<|\tau_k|\), use the adjoint assignment, and for equality
take the mean of the two assignments. This rule makes both the
subtracted matrix and the remaining matrix Hermitian.
In the first case,
\begin{equation}\label{eq:phase-difference-small-divisor}
 |\tau_h|^{-1}
 \le 2|q_{h-k}|^{-1}
 \le C(1+|h-k|_1).
\end{equation}
The last inequality follows from \eqref{eq:diophantine}.
Lemma~\ref{lem:matrix-envelope-verification} estimates the
resulting row and column sums using one angular weight in the
displacement.

When both phase columns have offset \(h\), write
\(H_{ij}(h,h)=F_{ij}(\tau_h)\), where
\(F_{ij}(t)=(\psi_i,\mathcal A_t\psi_j)\). We include the
unshifted value \(F_{ij}(0)=(\psi_i,r_j)\) in the defect.
Reflecting both angles makes \(F_{ij}(t)\) even in \(t\).
Lemma~\ref{lem:matrix-envelope-verification} shows that
\([F_{ij}(t)-F_{ij}(0)]/t^2\) is bounded even when a shifted
wave number crosses zero. It also bounds the difference
from the corresponding quotient at the flat profile by
\(O(\mu)\). Taking \(t=\tau_h\) supplies one factor
\(\tau_h\) for the phase row and one for the phase column.

This constructs a decomposed matrix
\(\widehat\Phi^*\mathcal A\widehat\Phi
   =\mathcal D M_{\mathrm u}\mathcal D+E_{\mathrm u}\).
Every subtracted entry is bounded by a convolution pairing with
one \(r_i\), so \(\|E_{\mathrm u}\|_{\mathscr M_\rho^0}
 \le C\|R\|_{\mathscr M_\rho^0}\).
The estimates above give
\(\|M_{\mathrm u}-M^0\|_{\mathscr M_\rho^0}\le C\mu\).
Indeed at the flat profile the two diagonal multipliers on a
carrier pair are \(\kappa_0t^2+d_i t\) and
\(\kappa_0t^2-d_i t\). Expressing them in the normalized
cosine and sine coordinates and dividing by the prescribed
phase factors gives \eqref{eq:y-phase-flat}.

\emph{Projection and Schur elimination.}
Write the mean and carrier rows of \(\widehat\Phi\) as
\((I-Q)\widehat\Phi=\Xi\mathcal D\).
The amplitude columns of \(\Xi\) are zero. For a forbidden index
\(c\in\{0,\pm e_1,\pm e_2\}\) the phase entry at offset \(h\) is
\((\widehat{\psi_i-\psi_i^0})_{c-h}/\tau_h\).
This formula uses the fact that the flat column is entirely near.
The graph-valued estimate for these five rows is
\(\|\Xi\|_{\rm graph}\le 2^4\mu\), as proved in
Lemma~\ref{lem:schur-weight-verification}.
Put \(\Phi=Q\widehat\Phi\). Substitution using
\eqref{eq:phase-columns} gives the exact identity
\[
 \Phi^*\mathcal A\Phi
 =\widehat\Phi^*\mathcal A\widehat\Phi
   +\mathcal D(-\Xi^*L-L^*\Xi+\Xi^*\mathcal A\Xi)\mathcal D
   -\mathcal D\Xi^*R-R^*\Xi\mathcal D .
\]

Take \(T=P_{\mathrm n}\Phi\). Its flat reference \(T^0\) is
block diagonal in the offsets and unitary on each group of four
coordinates. Both \(T^0\) and its inverse have bounded matrix
norm. Since \(T-T^0=O(\mu)\) in this norm, \(T,T^*\) and their
inverses are bounded by the Neumann series.
The far block of \(\mathcal A\Phi\) is
\[
 P_{\mathrm f}\mathcal A\Phi=L_{\mathrm f}\mathcal D+P_{\mathrm f}R,
 \ L_{\mathrm f}=P_{\mathrm f}(L-\mathcal A\Xi).
\]
Here \(L_{\mathrm f}=O(\mu)\) because its flat reference vanishes.
Completing the square in the far block gives
\begin{equation}\label{eq:phase-schur-lift}
 T^* S T
 =\Phi^*\mathcal A\Phi
  -(P_{\mathrm f}\mathcal A\Phi)^*D_{\mathrm f}^{-1}
                              (P_{\mathrm f}\mathcal A\Phi).
\end{equation}
Lemma~\ref{lem:schur-weight-verification} justifies this
identity in the directional graph spaces and estimates the
terms contributing to \(M\) and \(E\).
Since \(L_{\mathrm f}=O(\mu)\) and
\(\|R\|_{\mathscr M_\rho^0}=O(\mu)\), its estimates yield
\eqref{eq:y-offshell-factor}.

\emph{Inversion.}
Choose \(\delta\) small enough that
\(\kappa_0^2t^2-d_i^2\) stays separated from zero for
\(|t|\le\delta\). Then \(M^0\) and its inverse are block
diagonal with uniformly bounded entries. The bound for
\(M-M^0\) gives \(M^{-1}\) in \(\mathscr M_\rho^0\)
by the Neumann series. Let \(\widetilde S\) be the near Schur complement of the auxiliary operator. Then
\[
 \widetilde S^{-1}
   =T\mathcal D^{-1}M^{-1}\mathcal D^{-1}T^* .
\]
Write \(u_a=P_a u\) and \(f_a=P_a f\) for
\(a={\rm n},{\rm f}\). The block equations give
\[
 u_{\rm n}=\widetilde S^{-1}
 \bigl(f_{\rm n}-P_{\rm n}\mathcal A P_{\rm f}D_{\rm f}^{-1}f_{\rm f}\bigr),
 \ %
 u_{\rm f}=D_{\rm f}^{-1}
 \bigl(f_{\rm f}-P_{\rm f}\mathcal A P_{\rm n}u_{\rm n}\bigr).
\]
The block maps are bounded on their directional graph spaces.
Each \(\mathcal D^{-1}\) costs one inverse power of the strip
loss by \eqref{eq:diophantine}. The two extra angular weights
in \(X^2_{\rho'}\) cost two further powers. This gives the
first two bounds in \eqref{eq:y-offshell-inverses}. The last bound follows
by conjugating \(E\) with the bounded inverse basis maps.
These inverses give uniqueness on the directional graph space
because \(\mathcal D\) is injective and both \(M\) and
\(D_{\mathrm f}\) are invertible.

Complex conjugation and simultaneous reversal of the angles
permute each pair of offsets \(h,-h\). Under angle reversal the
phase columns acquire a minus sign and the amplitude columns
do not. The comparisons of \(|\tau_h|\) in the defect assignment
are invariant under both operations. The diagonal defect
assignment and the Fourier projections also have these
symmetries. The far term in \(\mathcal D M\mathcal D\) uses
\(L_{\rm f}\mathcal D\) in place of \(P_{\rm f}\mathcal A\Phi\).
Both \(P_{\rm f}\mathcal A\Phi\) and \(P_{\rm f}R\) have the
symmetries of their columns, so their difference does too. Hence the physical defect
\(T^{-*}ET^{-1}\) and the auxiliary inverse preserve realness and
evenness. If \(G=0\), covariance gives \(R=0\), and
all defect terms vanish. At positive width, the
exponentially summable matrix bounds imply boundedness in
each fixed angular Sobolev space. The two diagonal inverse
factors then give the asserted two-derivative estimate for
the exact complement.
\end{proof}

\subsection{Holomorphic families and phases on the axes}
\label{sec:complex-phase}

The proof admits the following version for analytic families.
Let \(\zeta\) range over a conjugation-invariant polydisc and
let \(\eta(\zeta)\) and \(p(\zeta)\) be holomorphic with values in
\(X_\rho^2\) and \(\C^2\), real for real \(\zeta\), with the profile
mean zero and even. Supply two holomorphic odd, mean-zero phase
vectors \(\psi_i(\zeta)\) with values in \(X_\rho^1\),
close to \(\psi_i^0\) and real for real \(\zeta\).
One may use these vectors even at a
vanishing carrier amplitude. Assume the bounds in
\eqref{eq:phase-smallness} with a uniform small \(\mu\).
The matrices in the factorization and, for each fixed
\(\rho'<\rho\), the auxiliary inverse between the stated spaces
are holomorphic. The defect bound becomes
\begin{equation*} \|E\|_{\mathscr M_\rho^0}
 \le C_\delta\sum_i\|\mathcal A\psi_i\|_{Y_\rho^0}.
\end{equation*}
The residual norms are the same at \(\zeta\) and \(\bar\zeta\)
because the corresponding torus functions are complex conjugates,
which preserves the Wiener norm. Supplied phases satisfying
\(\mathcal A\psi_i=0\) give zero defect.

Here are the complexification details. For any matrix \(L\) used
in the proof put \(L^\sharp(\zeta)=L(\bar\zeta)^*\).
This is holomorphic, agrees with \(L^*\) on real parameters,
and satisfies \((UV)^\sharp=V^\sharp U^\sharp\).
The constant real matrix \(\mathcal D\) satisfies
\(\mathcal D^\sharp=\mathcal D\).
In \eqref{eq:y-shifted-form} for complex \(\zeta\) conjugate the
test functions and their differentiated values, while the
coefficients \(u,v,\eta,b,\kappa,J^{-3/2}\) all take their
holomorphic values at \(\zeta\). In particular the first factor
in the capillary term is
\(u\,\overline{D_t f}-v\,\overline{\Lambda_t f}\).
The shifted symbols are fixed for each real \(t\), and the
coefficient bounds give the same pointwise envelopes
\eqref{eq:phase-envelope} on the complex domain. In pairings
involving \(L^\sharp\) use test vectors at \(\bar\zeta\).
The diagonal expansion still has two odd mean-zero inputs,
and the reflection in \(t\) and the quadratic bound
\eqref{eq:phase-cusp-bound} still apply. All the off-diagonal
assignments use the fixed numbers \(|\tau_h|,|\tau_k|\).
The forbidden-mode and completed-square identities use
\(\sharp\) in place of \( * \). In particular
\(\mathcal A^\sharp=\mathcal A\) and
\((D_{\rm f}^{-1})^\sharp=D_{\rm f}^{-1}\), first on the real locus
and then by holomorphy. This gives
\[
 T^\sharp S T=\mathcal D M\mathcal D+E .
\]
The absolute estimates in the proof apply unchanged to the
reflected matrix products. They give the stated defect bound
and the same uniform small perturbation of \(M^0\).

The divided entries are holomorphic in \(\zeta\) since their
divisors depend only on the lattice. The uniform weighted
row and column bounds imply Banach-valued holomorphy in the
matrix norm. Indeed, take the Taylor coefficients entrywise
by Cauchy's formula on an interior polydisc, sum their weighted
absolute values row by row and column by column, and use the
uniform matrix bound on the contour. The resulting power series
converges in the matrix norm on a smaller polydisc. This argument
also proves holomorphy of the reflected adjoint. The Neumann
inverses are holomorphic in the same norm. The two fixed
divisions by \(\tau_h\) give the auxiliary inverse holomorphically
between any two of the nested analytic spaces in
\eqref{eq:y-offshell-inverses}.

\subsection{Verification of the weighted matrix estimates}
\label{sec:weighted-matrix-verification}

\begin{lemma}
\label{lem:matrix-envelope-verification}
The common envelope in \eqref{eq:phase-envelope} is valid at the
input width $\rho$, including its first divided difference and the
corresponding flat differences. The distinct-offset phase block in
the proof of Theorem~\ref{thm:y-offshell-phase} is bounded in
$\mathscr M_\rho^0$ by a convolution with one angular displacement
weight. For phase entries with the same offset, the quotient
\([F_{ij}(t)-F_{ij}(0)]/t^2\) is bounded by products of the
phase \(X_\rho^1\) norms and the coefficient norms. In both
cases the difference from the corresponding flat entries
is \(O(\mu)\) at the same width.
\end{lemma}

\begin{proof}
Write $w_j(m)=e^{\rho|m|_1}(1+|m|_1)^j$. For an input
label set of multiplicity at most $m_{\rm in}$ and an output
label set of multiplicity at most $m_{\rm out}$, an entrywise
bound $|B_{\alpha\beta}|\le b(l(\alpha)-l(\beta))$ gives
\begin{align*}
 \sup_\alpha\sum_\beta w_j(l(\alpha)-l(\beta))|B_{\alpha\beta}|
  &\le m_{\rm in}\sum_d w_j(d)b(d),\\
 \sup_\beta\sum_\alpha w_j(l(\alpha)-l(\beta))|B_{\alpha\beta}|
  &\le m_{\rm out}\sum_d w_j(d)b(d).
\end{align*}
Indeed at a fixed row and displacement there are at most
$m_{\rm in}$ column labels, and at a fixed column and
displacement at most $m_{\rm out}$ row labels. Fourier labels
have multiplicity one and the offset labels have multiplicity
four. For products, submultiplicativity bounds the weighted
row sum of $B_1B_2$ by the row sum of $B_1$ times the supremum
row sum of $B_2$. The column estimate follows by summing in
the reverse order. The sums are absolute. For maps between graph
and raw spaces this applies to $W_{\rm out}BW_{\rm in}^{-1}$,
where each $W$ is either the identity or the directional
graph multiplier $\langle q\rangle^2$. The intermediate
weights cancel under composition.

For the Hessian, \,\eqref{eq:y-shifted-form} is a sum of forms
$(P_t f,c_j Q_t w)$ with the following coefficient and
multiplier pairs. The two identical capillary coefficients
attached to the cross terms are listed together:
\[
\begin{array}{c|c}
 c_j & (P_t,Q_t)\\ \hline
 gu &(1,1)\\
 g\eta &(1,\Lambda_t),\ (\Lambda_t,1)\\
 -2b &(1,\Lambda_t)\\
 \kappa u^2J^{-3/2} &(D_t,D_t)\\
 -\kappa uvJ^{-3/2} &(D_t,\Lambda_t),\ (\Lambda_t,D_t)\\
 \kappa v^2J^{-3/2} &(\Lambda_t,\Lambda_t)
\end{array}
\]
The $(l,k)$ entry of one term is
$\overline{P_t(q_l)}\,\widehat{c_j}(l-k)\,Q_t(q_k)$.
On the complex parameter family only the test symbol is conjugated;
the coefficient is used at the given parameter. Each symbol has
modulus at most $1+|q|$, and its variation is bounded by $|t|$.
Thus the undivided term plus its first divided difference has
an absolute bound
\[
 3(1+|q_l|)(1+|q_k|)|\widehat{c_j}(l-k)|
 \le 6(1+|q_{l-k}|)|\widehat{c_j}(l-k)|\langle q_k\rangle^2 .
\]
The sum over the listed terms is the required envelope. The
coefficient algebra with norm
$\sum_d w_j(d)(1+|q_d|)|\widehat c(d)|$ is submultiplicative.
The profile graph norm supplies the one additional physical
power on $u,v$ beyond the derivatives used to form them.
The binomial series and product differences therefore give the
envelope and its difference bound in this algebra. At $j=1$
this proves \eqref{eq:phase-envelope}; $j=2$ also supplies
\eqref{eq:quantitative-phase-hessian} with the explicit
constants of Proposition~\ref{prop:quantitative-phase}.

In the distinct-offset case $|\tau_k|\le|\tau_h|$, write $d=h-k$
and consider the column assignment. At equality it is averaged
with the row assignment. After the first division the exact pairing is
\[
 \sum_{m,n}\overline{\widehat\psi_i(m)}
       \left[\frac{\mathcal A_{\tau_k}-\mathcal A_0}{\tau_k}\right]_{m+d,n}
                    \widehat\psi_j(n).
\]
Its absolute value is bounded by
the convolution of the reflected absolute test coefficients,
the envelope \(a\) in \eqref{eq:phase-envelope}, and the
absolute input coefficients weighted by \(\langle q_n\rangle^2\).
This last factor is the input graph weight.
The remaining inverse detuning is at most $4(1+|d|_1)$ by
\eqref{eq:phase-difference-small-divisor}. Thus with the
$Y_\rho^1$ norms of the three convolution factors this gives
both matrix sums at unchanged $\rho$. Replacing one factor
at a time by its flat difference gives the $O(\mu)$ difference
estimate. Reversing $(h,i)$ and $(k,j)$ takes an adjoint with
the same row and column bounds; the rule selecting the smaller
detuning amounts to entrywise masks of these two envelopes.
The equal-size rule takes their average. Neither operation
increases the sum of the two majorants.

For the pairings \(F_{ij}\) at a common offset, first estimate
the shifted absolute-value multiplier on the mean-zero phases.
For \(\ell\ne0\),
\begin{equation}\label{eq:phase-cusp-bound}
 \bigl||q_\ell+t|-|q_\ell|-t\operatorname{sgn}(q_\ell)\bigr|
 \le \frac{2|t|^2}{|q_\ell|}
 \le C|t|^2(1+|\ell|_1).
\end{equation}
The numerator vanishes unless the segment from \(q_\ell\) to
\(q_\ell+t\) reaches zero, in which case \(|q_\ell|\le|t|\).
The angular bound follows from \eqref{eq:diophantine}.
Define \(Z_i(t)\) by
\(\Lambda_t\psi_i=\Lambda\psi_i+t\mathsf S\psi_i+t^2Z_i(t)\),
where \(\mathsf S\) has symbol \(\sgn q_\ell\). Explicitly,
for \(t\ne0\) its nonzero-index entries are
\[
 \widehat Z_i(t)_\ell
 =\frac{|q_\ell+t|-|q_\ell|-t\sgn q_\ell}{t^2}
        \widehat\psi_i(\ell),\ \ell\ne0,
 \ \widehat Z_i(t)_0=0 .
\]
The last equality uses the zero mean of the phase.
Equation \eqref{eq:phase-cusp-bound} gives
\(\|Z_i(t)\|_{Y_\rho^0}\le4\|\psi_i\|_{X_\rho^1}\)
and the same operator bound on differences of phases.
Write
\[
 U_i=uD\psi_i-v\Lambda\psi_i,\ %
 V_i=iu\psi_i-v\mathsf S\psi_i,\ W_i(t)=-vZ_i(t).
\]
The capillary factors in \eqref{eq:y-shifted-form} are
exactly \(U_i+tV_i+t^2W_i(t)\). Let \(\mathsf J f(\theta)=f(-\theta)\).
Then \(\mathsf J D_t\mathsf J=-D_{-t}\) and
\(\mathsf J\Lambda_t\mathsf J=\Lambda_{-t}\).
In \eqref{eq:y-shifted-form}, \(u,J\) are even and \(v\)
is odd, so \(\mathsf J\mathcal A_t\mathsf J=\mathcal A_{-t}\).
Both phase vectors are odd, so \(F_{ij}(-t)=F_{ij}(t)\).
The multiplier expansion gives a linear term in \(t\) with
a remainder bounded by \(O(t^2)\). Comparing \(t\) with
\(-t\) shows that the linear coefficient is zero. With
\(F_{ij}(0)\) included in the defect, the real case gives
\begin{equation}\label{eq:coincident-quotient-expanded}
\begin{split}
\frac{F_{ij}(t)-F_{ij}(0)}{t^2}
 &=g\langle\eta(\overline{\psi_i}Z_j+\overline Z_i\psi_j)\rangle
        -2b\langle\overline{\psi_i}Z_j\rangle\\
 &\ +\kappa\Big\langle J^{-3/2}\big[
   \overline U_iW_j+\overline V_iV_j+\overline W_i U_j
   +t(\overline V_iW_j+\overline W_iV_j)
   +t^2\overline W_iW_j\big]\Big\rangle .
\end{split}
\end{equation}
Every mean here is the zero Fourier coefficient of an
absolutely summable convolution. The bounds on \(Z_i\)
account for possible crossings of \(q_\ell+t=0\) at the
input frequency. Each of the six capillary products has
a flat-difference bound obtained by replacing one factor
at a time. The gravity and kinetic products have the
same property. This gives \(O(\mu)\) for each entry of
the divided difference from the flat matrix at the
original width. The coincident-offset block has only two
phase indices in each row and column. For complex
parameter families the same calculation uses the
reflected test vector, with the profile coefficients kept
at the original parameter as in
Section~\ref{sec:complex-phase}.
\end{proof}

\begin{lemma}
\label{lem:schur-weight-verification}
Let $r_*=\sum_i\|\mathcal A\psi_i\|_{Y_\rho^0}$, with the
reflected maximum used for a holomorphic family. In the
notation of the phase proof, the total normalized correction
and defect obey
\begin{align*}
 &\|M-M_{\rm u}\|\le
 2\|\Xi\|_{\rm graph}\|L\|
 +\|\Xi\|_{\rm graph}^2\|\mathcal A\|_{X\to Y}
 +\|D_{\rm f}^{-1}\|_{\rm graph}\|L_{\rm f}\|^2,\\
 &\|E\|\le \|E_{\rm u}\|+2\|\Xi\|_{\rm graph}r_*
 +\|D_{\rm f}^{-1}\|_{\rm graph}
        \bigl(2\|L_{\rm f}\|r_*+r_*^2\bigr).
\end{align*}
The matrix norms here use $\mathscr M_\rho^0$. The graph
norms of $\Xi$ and $D_{\rm f}^{-1}$ include the directional
weight on output rows. The norm of $\mathcal A$ from graph
space to output space divides out the weight on input columns. In particular they hold without a
Fourier cutoff and with no loss of width.
\end{lemma}

\begin{proof}
For the deletion of forbidden coordinates, a nonzero entry
of $\Xi$ is $\widehat{\psi_i-\psi_i^0}(c-h)/\tau_h$, with
$|c|_1\le1$. The graph weight at this fixed Fourier row is at
most three, and $|\tau_h|^{-1}\le2(1+|c-h|_1)$. The row sum uses
the $Y_\rho^1$ sum in $c-h$ for each phase type; the column sum
uses a subset of the same sum, because $c$ takes only the five
forbidden values. Hence the graph-valued norm is at most
$2^4\mu$. The adjoint $\Xi^\sharp$ is bounded from the raw
space by this estimate, since a graph-to-raw embedding has norm
one. Substitution in $\Phi=\widehat\Phi-\Xi\mathcal D$ and
$\mathcal A\widehat\Phi=L\mathcal D+R$ gives the normalized
terms $-\Xi^\sharp L-L^\sharp\Xi+\Xi^\sharp\mathcal A\Xi$
and the two residual terms
$-\mathcal D\Xi^\sharp R-R^\sharp\Xi\mathcal D$.
Since $\|\mathcal D\|\le1$ and $\|R\|\le r_*$, multiplication
gives the first contributions in the stated bounds. In these
products $\Xi$ takes values in the graph space and the adjoint
uses raw inputs; $\Xi^\sharp$ is never assigned an additional
graph weight.

Let $H_{ab}=P_a Q\mathcal A QP_b$ for $a,b\in
\{\mathrm n,\mathrm f\}$. Write $\Phi=(T,V)^{\mathsf T}$ and
$B= P_{\rm f}\mathcal A\Phi=H_{\rm fn}T+D_{\rm f}V$.
Since $D_{\rm f}^\sharp=D_{\rm f}$ and
$H_{\rm nf}=H_{\rm fn}^\sharp$, expanding
$\Phi^\sharp Q\mathcal A Q\Phi-B^\sharp D_{\rm f}^{-1}B$
cancels the terms with $V$ and leaves
$T^\sharp(H_{\rm nn}-H_{\rm nf}D_{\rm f}^{-1}H_{\rm fn})T$.
This proves the completed-square identity on the graph domain.
For rigor, first compute on finitely supported offset vectors;
all factor products extend by the weighted matrix bounds.
In particular $B$ and its split parts take values in the raw far
space, $D_{\rm f}^{-1}$ takes raw far data to the directional
graph space, and the adjoints are then applied through the
norm-one graph-to-raw embedding. The flat diagonal inverse and
Neumann series supply this graph mapping on the full far set.

Now $B=L_{\rm f}\mathcal D+R_{\rm f}$, with
$R_{\rm f}=P_{\rm f}R$. The far contribution to the normalized
matrix is exactly $-L_{\rm f}^\sharp D_{\rm f}^{-1}L_{\rm f}$.
Its defect consists of the two cross terms with one $R_{\rm f}$
and the term $-R_{\rm f}^\sharp D_{\rm f}^{-1}R_{\rm f}$.
Applying the product estimate to these three products gives the
remaining terms in the displayed bounds. The residual in the
unprojected form, $E_{\rm u}$, is assembled from entrywise masks of
$\widehat\Phi^\sharp R$ and its adjoint, with the same-offset
entries counted once. Thus $\|E_{\rm u}\|\le2\|\widehat\Phi\|r_*$.
Also $r_*=O(\mu)$ by subtracting
$\mathcal A^0\psi_i^0=0$ in each column. The last quadratic
term of the defect bound therefore remains $O(r_*)$ for
bounded small $\mu$. This proves the lemma.
\end{proof}

The two inverse detuning factors are interpreted between nested
angular widths. For loss $d/2$, the phase multiplier obeys
\[
 \sup_{h\in\mathcal J_\delta}
     |\tau_h|^{-1}e^{-(d/2)|h|_1}
 \le r\sup_{x\ge0}x e^{-(d/2)x} = \frac{2r}{ed} .
\]
The amplitude multiplier is one. Between these factors all
matrix multiplications and both far graph maps are bounded at
the current width, by the matrix norm. Thus the two losses
combine to $O(d^{-2})$ as a map to the directional graph space.
Using half the available loss for this construction and applying
the inclusion with the extra two angular weights on the other
half gives the claimed $O(d^{-4})$ estimate. This calculation
is uniform in the offset size and uses a positive separation
between the input and output widths.

\subsection{Explicit bounds for the phase factorization}
\label{sec:quantitative-phase}

For the estimates in this subsection we divide $b,\kappa,C$ and the
variational functional by $g$, so that $g=1$, and
take $\delta=1/16$. The constants below apply both to the real proof and
to the holomorphic version in Section~\ref{sec:complex-phase}.

\begin{proposition}\label{prop:quantitative-phase}
Suppose $0<\rho\le1$ and $\mu\le 2^{-38}$ in
\eqref{eq:phase-smallness}, where the phase vectors may be
chosen as in Section~\ref{sec:complex-phase}. Set $r_*=\sum_i
\|\mathcal A\psi_i\|_{Y_\rho^0}$. For a holomorphic family, bounds
for $\mu$ and $r_*$ may be taken jointly at a parameter and its
reflected parameter. With the notation of Theorem~\ref{thm:y-offshell-phase},
\begin{gather*}
 \|D_{\mathrm f}^{-1}\|_{\rm graph}\le 2^{14},\ %
 \|T\|,\ \|T^{-1}\|,\ \|T^\sharp\|,\ \|T^{-\sharp}\|\le2^4,\\
 \|M-M^0\|_{\mathscr M_\rho^0}\le2^{31}\mu,\ %
 \|M^{-1}\|_{\mathscr M_\rho^0}\le2^7,\ %
 \|E\|_{\mathscr M_\rho^0}\le2^{11}r_* .
\end{gather*}
Write $R_Q=\widetilde{\mathcal A}^{-1}Q$ for the complement
inverse extended by zero on the excluded modes, and
$\mathcal E=(T^\sharp)^{-1}ET^{-1}$ for the defect extended
by zero off the near block.
For $0<d\le\rho$,
\begin{equation}\label{eq:quantitative-phase-inverse}
 \|R_Q\|_{Y_\rho^0\to X_{\rho-d}^0}\le2^{23}d^{-2},\ %
 \|R_Q\|_{Y_\rho^0\to X_{\rho-d}^2}\le2^{29}d^{-4},\ %
 \|\mathcal E\|_{X_\rho^0\to Y_\rho^0}\le2^{19}r_* .
\end{equation}
Independently of the phase bounds, when
$\|\eta\|_{X_\rho^2}\le2^{-6}$ and $|p-p_0|_1\le1$ the
undivided Hessian perturbation satisfies
\begin{equation}\label{eq:quantitative-phase-hessian}
 \|\mathcal A-\mathcal A^0\|_{X_\rho^j\to Y_\rho^j}
 \le2^{10}\bigl(\|\eta\|_{X_\rho^2}+|p-p_0|_1\bigr),
 \ j=0,2.
\end{equation}
\end{proposition}

\begin{proof}
All matrix norms without a subscript are $\mathscr M_\rho^0$,
with directional graph weights on the indicated inputs or outputs.
In particular the far inverse graph norm is the matrix norm
after multiplying its output rows by $\langle q_l\rangle^2$.
We count constants in the operations of the preceding proof.
The same absolute-value estimates apply with $\sharp$ in place
of $*$.

\emph{Shifted coefficient estimates.}
Set $\nu=\|\eta\|_{X_\rho^2}$ and use the algebra norm with weight
$e^{\rho|l|_1}(1+|l|_1)^j(1+|q_l|)$ for $j=1$ or $j=2$.
In either norm $\eta$, $s=\Lambda\eta$ and $v=D\eta$ are bounded
by $2\nu$. With $F_J=J^{-3/2}$, the estimates
$\|J-1\|\le4\nu+8\nu^2\le5\nu$ and the binomial series give
$\|F_J\|\le2$ and $\|F_J-1\|\le20\nu$. Indeed the derivative of
$(1-x)^{-3/2}$ is at most $4$ in absolute value for
$0\le x\le1/8$. As $u=1+s$, these inequalities give
\[
 \|u^2F_J\|\le4,\ \|u^2F_J-1\|\le30\nu,\ %
 \|uv F_J\|\le5\nu,\ \|v^2F_J\|\le\nu .
\]
For example, $\|u^2-1\|\le5\nu$, and $2(2\nu)^2\le\nu$.
In \eqref{eq:y-shifted-form} the sum of the coefficient norms
is at most $16$. Its gravity, kinetic and capillary parts are
at most $1+6\nu$, $2|b|\le4$ and
$2|\kappa|(1+4\nu)^2<5$, respectively. For the corresponding
differences from flat the three bounds are $6\nu$, $2|b-b_0|$
and $52\nu+4|\kappa-\kappa_0|$.

For each coefficient multiplication, the sum of the undivided
symbol factor and its first divided difference is bounded by
$3(1+|q_l|)(1+|q_k|)$. This follows from the product rule for
differences and the symbol Lipschitz constant one. Since
\[
 (1+|q_l|)(1+|q_k|)
 \le 2(1+|q_{l-k}|)\langle q_k\rangle^2,
\]
the envelope $a$ of \eqref{eq:phase-envelope} can be taken with
$\|a\|_{Y_\rho^j}\le2^7$ and its flat difference envelope with
norm at most $2^{10}(\nu+|p-p_0|_1)$, for $j=1,2$.
These estimates give \eqref{eq:quantitative-phase-hessian}
at $t=0$. On the far set with $x=|q|\le4$, the two distances
$|x-1|,|x-r|$ are at least $\delta$, and at least one exceeds
$1/8$. With $\kappa_0>1/2$ and $\langle x\rangle^2<32$ this gives
$|m_0(q)|/\langle q\rangle^2\ge2^{-13}$. For $x\ge4$ both
distances are at least $x/2$, giving a stronger bound.
The flat far inverse has graph norm at most $2^{13}$.
Its Neumann perturbation costs at most $2^{23}\mu\le1/2$,
giving $\|D_{\mathrm f}^{-1}\|_{\rm graph}\le2^{14}$.

\emph{Bounds before the forbidden-mode projection.}
A normalized flat sine or cosine has $X_\rho^1$ norm at most
$2^5$, since the sum of the two signed coefficients is $\sqrt2$
in absolute value, the graph weight is at most $3$, the angular
weight is $2$, and $e^\rho<3$. Each trial column has unshifted
$X_\rho^1$ norm bounded by $N_{\rm col}=2^6$. Summing the four column
types in \eqref{eq:phase-columns} gives
\[
 \|\widehat\Phi\|,\|\widehat\Phi^\sharp\|\le2^8,\ %
 \|\widehat\Phi-\widehat\Phi^0\|\le2^2\mu,\ %
 \|L\|\le2^{15},\ \|L-L^0\|\le2^{19}\mu .
\]
Here $\widehat\Phi$ is estimated with raw output weights. For
$L-L^0$ the entry envelope of each column type has norm at most
$2^{10}\mu N_{\rm col}+2^7\mu$. The matrix of translated residuals
satisfies $\|R\|\le r_*$. Writing
$\mathcal A\psi_i=(\mathcal A-\mathcal A^0)\psi_i^0
+\mathcal A(\psi_i-\psi_i^0)$ and using the flat column
norms $\|\psi_i^0\|_{X_\rho^1}\le2^5$ gives
$r_*\le(2^{16}+2^7)\mu<2^{17}\mu$ when $\mu>0$.

For the amplitude-bearing entries of $M_{\rm u}$ the difference
from flat has norm at most $2^{29}\mu$. In fact the product
difference for $\widehat\Phi^\sharp L$ is at most
$(2^8\cdot2^{19}+2^2\cdot2^{15})\mu$, and adding the adjoint
costs a factor of two. For distinct phase offsets the difference
of the convolution envelopes before the second division has
$Y_\rho^1$ norm at most
\[
 \mu 2^7N_{\rm col}+N_{\rm col}2^{10}\mu N_{\rm col}+N_{\rm col}2^7\mu\le2^{23}\mu .
\]
By \eqref{eq:phase-difference-small-divisor} the second division
is bounded by $4(1+|h-k|_1)$, whose angular factor is already
in this estimate. Summing over both orientations and both
phase types gives $2^{27}\mu$ in $\mathscr M_\rho^0$.

For coincident phase offsets write
$\Lambda_t\psi_i=\Lambda\psi_i+t\mathsf S\psi_i+t^2Z_i(t)$
as in \eqref{eq:phase-cusp-bound}, where $\mathsf S$ has symbol
$\sgn q$. Then $\|Z_i(t)\|_{Y_\rho^0}\le4N_{\rm col}$ and the
change from its flat counterpart is at most $4\mu$.
The difference from flat of the quadratic remainder divided
by $t^2$ is bounded by $8N_{\rm col}^2\mu$ for gravity and
$(8N_{\rm col}^2+32N_{\rm col})\mu$ for the kinetic term. These bounds follow
by replacing the coefficient and the two phase factors in turn;
the mass term is independent of $t$. In the capillary term the
three coefficient vectors of the differentiated phase factor in
\eqref{eq:coincident-quotient-expanded} are
\[
 U_i=uD\psi_i-v\Lambda\psi_i,\ %
 V_i=iu\psi_i-v\mathsf S\psi_i,\ W_i(t)=-vZ_i(t).
\]
Their $Y_\rho^0$ norms are at most $2^8$, and their differences
from flat at most $2^9\mu$. The corresponding bounds for
$\kappa F_J$ are $2^2$ and $2^5\mu$. There are six terms in
the product after retaining only the quadratic and higher terms:
the orders from the two factors are $(0,2),(1,1),(2,0),
(1,2),(2,1),(2,2)$. After division by $t^2$, any remaining
powers of $t$ have modulus at most one. Each change from flat
is bounded by
\[
 2^5\mu(2^8)^2+2\cdot2^2\cdot2^9\mu\cdot2^8<2^{22}\mu .
\]
With gravity and kinetic terms this gives $2^{26}\mu$ per
entry and $2^{27}\mu$ for the coincident-offset phase block.
Thus $\|M_{\rm u}-M^0\|\le2^{30}\mu$. The subtracted residual
entries are masks of $\widehat\Phi^\sharp R$ and its adjoint,
so $\|E_{\rm u}\|\le2^9r_*$.

\emph{Projection and Schur correction.}
For each forbidden index $c$ we have $|c|_1\le1$ and row
graph weight at most three. The estimate
$|\tau_h|^{-1}\le2(1+|c-h|_1)$ in the formula for $\Xi$ gives
$\|\Xi\|_{\rm graph}\le2^4\mu$ by summing the row and column
envelopes in $\psi_i-\psi_i^0$. The normalized projection
correction has norm at most
$2\cdot2^4\mu\cdot2^{15}+2^4\mu\cdot2^7\cdot2^4\mu
\le2^{21}\mu$, and the defect gains at most $2^5\mu r_*$.
Whenever a graph-valued vector feeds an adjoint in these products,
we embed it into the raw space with norm one. The flat near basis
and its inverse have norm at most $\sqrt2e^\rho<2^3$. Its
perturbation is bounded by $2^2\mu$, so the four basis norms
in the proposition are bounded by $2^4$.

In \eqref{eq:phase-schur-lift}, \(P_{\mathrm f}L^0=0\)
and the bound on \(\Xi\) give \(\|L_{\mathrm f}\|\le2^{20}\mu\).
Eliminating the far block therefore contributes at most
\(2^{54}\mu^2\) to \(M\). The terms containing the residual
columns have norm at most
\[
 2^{14}(2\cdot2^{20}\mu r_*+r_*^2)\le2^{36}\mu r_* .
\]
Together with the previous contributions this gives
$\|M-M^0\|\le2^{31}\mu$ and $\|E\|\le2^{11}r_*$. Each flat
block in \eqref{eq:y-phase-flat} has absolute determinant
greater than $1/32$, using $|d_i|>1/4$ and $|\tau_h|\le1/16$.
Its inverse row and column sums are at most $2^6$.
The smallness condition $2^6\cdot2^{31}\mu\le1/2$ gives $\|M^{-1}\|\le2^7$.
Multiplication by the two inverse basis maps gives the claimed
bound on $\mathcal E$.

\emph{Analytic width loss.}
Both off-diagonal Hessian blocks have graph-to-output norm at
most $2^{10}\mu$ because they vanish at flat. Composing each
with the far inverse costs at most $2^{24}\mu\le2^{-14}$.
Give each occurrence of $\mathcal D^{-1}$ loss $d/2$, with
norm at most $4/d$ by \eqref{eq:diophantine}. The map from
\(f\) to the right-hand side of the near equation has norm
less than two. Thus \(f\mapsto u_{\rm n}\) has norm at most
\(2^{20}d^{-2}\) before applying the directional graph weight.
The near graph
weight is less than four. The far back substitution costs
at most $2^{14}+2^{-14}\cdot2^{22}d^{-2}$, giving the full
bound $2^{23}d^{-2}$. Finally apply it with loss $d/2$ and
use $(1+|l|_1)^2e^{-(d/2)|l|_1}\le16d^{-2}$ to pay the
two extra angular powers. This gives $2^{29}d^{-4}$.
\end{proof}

\section{An analytic amplitude family with certified radius}\label{sec:iteration}

We solve the exact torus equation with prescribed cosine coefficients.
The construction is uniform down to either coordinate axis of the
amplitude bidisc, whose radius is \(a_*=2^{-54}\). We work with \(g=1\) by dividing the functional, its
derivatives, and \(b,\kappa,C\) by \(g\). The amplitudes
and wave numbers keep their original scales. The parameters
\(p_0\) and \(p\) in this section use that normalization until
physical units are restored in Section~\ref{sec:intensity-map}.

\subsection{Holomorphic profiles on the amplitude bidisc}

Fix \(0<a\le a_*\) and let
\(\mathbb D_a^2=\{(A,B)\in\C^2: |A|,|B|<a\}\).
Use \(a_1=A,\ a_2=B\) and the supremum norms of bounded
holomorphic maps from this polydisc to the indicated Banach
spaces. If a map \(f\) vanishes on \(a_i=0\), then
\begin{equation}\label{eq:schwarz-amplitude}
 \sup_{\mathbb D_a^2}\|f/a_i\|
 \le a^{-1}\sup_{\mathbb D_a^2}\|f\|.
\end{equation}
The quotient extends holomorphically across the axis.
Fix the other coordinate and apply the scalar maximum
principle to each bounded linear functional of the quotient
on \(|a_i|\le s<a\). Let \(s\to a^-\) and use duality.

Write \(e=A\cos\theta_1+B\cos\theta_2\) and \(\eta=e+w\)
with \(Qw=w\). Require \(\eta\) to have mean zero, be even
under joint reflection \(\theta\mapsto-\theta\), and be
independent of \(\theta_i\) on the axis \(a_i=0\).
Both \(\eta\) and \(p\) are real for real amplitudes. On \(1/2\le\rho\le1\) assume the trial bound
\begin{equation*} \sup_{\mathbb D_a^2}\|w\|_{X_\rho^2}
 +\sup_{\mathbb D_a^2}|p-p_0|_1\le L a^2,\ L=2^{14}.
\end{equation*}
Since \(\partial_{\theta_i}w=0\) on \(a_i=0\), the phases
\[
 \psi_i=\psi_i^0-\frac{\sqrt2}{a_i}\partial_{\theta_i}w
\]
are holomorphic including on the axes, with
\(\sup\|\psi_i-\psi_i^0\|_{X_\rho^1}\le\sqrt2 L a\) by
\eqref{eq:schwarz-amplitude}. The residual \(f=G(\eta,p)\)
has the same axis independence as \(\eta\), since all
multiplications and Fourier multipliers preserve
independence of an angle. Writing
\(r_f=\sup_{\mathbb D_a^2}\|f\|_{Y_\rho^2}\), we obtain
\[
 \sup_{\mathbb D_a^2}\|\mathcal A\psi_i\|_{Y_\rho^0}
 =\sup_{\mathbb D_a^2}\|-\sqrt2\,\partial_{\theta_i}f/a_i\|_{Y_\rho^0}
 \le \sqrt2\,r_f/a .
\]
The covariance identity extends across the axes. The
holomorphic auxiliary inverse \(R_Q\) of
Section~\ref{sec:complex-phase} will be used with the
quantitative bounds of Proposition~\ref{prop:quantitative-phase}.

\subsection{The divided parameter equations}
\label{sec:carrier-step}

The carrier coefficients will use the \(\ell^1\) norm. Put
\(G_p=\mathrm d_pG(\eta,p)\) and
\begin{equation*} M_{\rm c}^0=\begin{pmatrix}-2&1\\-2r&r^2\end{pmatrix}.
\end{equation*}
The terms linear in \(\eta\) in \(G_b\) and \(G_\kappa\)
are \(-2\Lambda\eta\) and \(-D^2\eta\), respectively. At
\(\eta=e\), their carrier coefficients form \(\diag(A,B)M_{\rm c}^0\).
The corresponding divisors are \(A\) in the first row and \(B\)
in the second.

For complementary data \(f_Q\), the inverse \(R_Q\) solves
\((Q\mathcal A Q-\mathcal E)h=f_Q\). In a Newton step write
\(f=G(\eta,p)\), and let \(h\) and \(\pi\) denote the profile
and parameter corrections. Eliminating the complement gives
\begin{equation}\label{eq:carrier-correction}
 \begin{split}
 S_{\rm c}&=P_{\rm c}G_p-P_{\rm c}\mathcal A Q R_Q QG_p,\ %
 f_{\rm c}=-P_{\rm c}f+P_{\rm c}\mathcal A Q R_Q Qf,\\
 S_{\rm c}\pi&=f_{\rm c},\ %
 h=-R_Q(Qf+QG_p\pi).
 \end{split}
\end{equation}
The finite carrier coefficients of these formulas can be evaluated
at output width zero using the bound in
\eqref{eq:quantitative-phase-inverse}. This evaluation does
not constrain the width at which \(h\) is evaluated in the
second line.

\begin{lemma}
\label{lem:divided-border-verification}
Under the hypotheses of the invariant amplitude space, the
row quotients in \eqref{eq:carrier-correction} are holomorphic on
the full amplitude bidisc. If the divided parameter matrix is
invertible, the undivided modified equations hold over that bidisc,
and the original derivative obeys
\[
 G(\eta,p)+\mathrm dG(\eta,p)[h,\pi]=\mathcal Eh .
\]
In particular the only output of the original linearization
left after correction is supported in the near complement.
\end{lemma}

\begin{proof}
On $a_i=0$ let $\mathcal I_i$ consist of the Fourier modes
independent of $\theta_i$. The profile, $G$, and both parameter
columns belong to this space on that axis. The same is true of
the image of any input in $\mathcal I_i$ under the Hessian,
because multiplication by the profile coefficients and the Fourier
multipliers preserve it. After removing the mean and the surviving
carrier, the space $Q\mathcal I_i$ lies entirely in the far
set: its frequencies are noncarrier multiples of one or $r$.
The flat far inverse and its Neumann series preserve this subspace,
so the far solution to independent-angle forcing lies in
$Q\mathcal I_i$. Its near output is zero, including the
near-supported auxiliary defect. It is therefore the unique
auxiliary solution on the analytic scale. This proves that the
axis calculation does not require vanishing of the continued
phase vector belonging to the absent angle.

In \eqref{eq:carrier-correction}, the two terms in the $i$-th
row of each carrier expression are now zero on $a_i=0$.
The Schwarz quotient bound \eqref{eq:schwarz-amplitude} applies
to each row, with its usual row norm. Summing the two row bounds
costs at most $2/a$ in the carrier norms used in Section~4.
Solving the divided system and multiplying row $i$ by $a_i$
recovers both undivided equations, also on the corresponding
axis by holomorphy. Their complementary part is
$(Q\mathcal A Q-\mathcal E)h+QG_p\pi=-QG$. On the carriers the
equation is $P_{\rm c}\mathcal A Qh+P_{\rm c}G_p\pi=-P_{\rm c}G$.
Combining them gives the stated identity, and the same
independent-angle calculation shows $h\in\mathcal I_i$ on
each axis.
\end{proof}

The undivided system \eqref{eq:carrier-correction}
also applies to the fixed real amplitudes in
Section~\ref{sec:posterior}.

\begin{lemma}
\label{lem:width-ledger}
Let \(d_j=(\Delta/2)2^{-j}\) be the successive losses of
width and suppose the residuals satisfy
\(r_{j+1}\le N d_j^{-8}r_j^2\) while the trial conditions
hold, where \(N\) and \(\Delta>0\) are fixed.
Set \(N_\Delta = N(2/\Delta)^8\) and \(s_j=N_\Delta2^{8(j+1)}r_j\).
Then \(s_{j+1}\le s_j^2\). If \(s_0<1\), this gives
\(r_j\le r_0\,2^{-8j}s_0^{2^j-1}\) at each validated step.
\end{lemma}

\begin{proof}
Substitute \(Nd_j^{-8}=N_\Delta2^{8j}\) into the recurrence.
Multiplication by \(N_\Delta2^{8(j+2)}\) gives the squared
bound for \(s_{j+1}\), and iteration proves the assertion.
\end{proof}

\subsection{The quadratic profile and the cubic carrier equations}
\label{sec:cubic-coefficients}

The first two polynomial corrections can be computed before
solving the infinite equation. Work in the \(g=1\)
normalization. Put \(s=\Lambda\eta,\ v=D\eta,\ d=D^2\eta,\ h=D\Lambda\eta\).
At the flat physical parameters \(C_0,\kappa_0\), the
quadratic and cubic terms of the Bernoulli expression
\(\mathcal R\) are
\begin{align*}
 Q_2(\eta)&=\tfrac{C_0}{2}(3s^2-v^2)+\kappa_0(2sd+vh),\\
 Q_3(\eta)&=-2C_0s^3+2C_0sv^2
   -\kappa_0(3s^2d-\tfrac32v^2d+3svh).
\end{align*}
They follow by expanding \(J^{-1}\) and
\(((1+s)d-vh)J^{-3/2}\). Since \(M_{\rm flat}e=0\)
and \(W-I\) is first order, \eqref{eq:equivalence}
identifies \(G_2(e)=P_0Q_2(e)\), where \(G_2\) is the
quadratic term of \(G(\cdot,p_0)\) and
\(M_{\rm flat}=1-C_0\Lambda-\kappa_0 D^2\).
Its Fourier support is complementary. The polynomial
\begin{equation}\label{eq:initial-state}
 w_2=-M_{\rm flat}^{-1}G_2(e)
\end{equation}
has cosine coefficients
\[
 \begin{array}{c|cccc}
 \ell &(2,0)&(0,2)&(1,1)&(1,-1)\\ \hline
 w_2 &-(2+3r)A^2/4 &(r-3)B^2/7 &-(1+r)AB/2 &-(3+2r)AB/2 .
 \end{array}
\]
These are the only nonzero cosine coefficients of \(w_2\).
The row is the deep-water specialization of
\cite[\S3, Eqs.~(3.31)--(3.32)]{wzfinite}, using \(A/2,B/2\) as
their signed Fourier amplitudes and converting the output
to cosine coefficients. We record it to fix these
normalizations and construct the initial approximation.

For the cubic compatibility equations, the direct contribution
is \(Q_3(e)\) and the quadratic feedback is
\(\mathrm dQ_2(e)[w_2]\). The general formal recursion
for the parameter corrections is given in
\cite[Eqs.~(3.33)--(3.35)]{wzfinite}.
We evaluate it here in the present physical normalization. Using the signed Fourier
coefficients \(A/2,B/2\) at the two pairs of carriers and
doubling the positive outputs gives
\[
 \diag(A,B)\,T_{\rm cub}\begin{pmatrix}A^2\\B^2\end{pmatrix},\ %
 T_{\rm cub}=-\begin{pmatrix}
 (20+19r)/16 & 5(1+r)/2\\
 5(1+r)/2 & (16+25r)/28
 \end{pmatrix}.
\]
For example the first carrier coefficient at \(B=0\) is
the sum of \((-1+r/16)A^3\) from \(Q_3\) and
\((-1/4-5r/4)A^3\) from the quadratic feedback.
The two physical parameters contribute
\(\diag(A,B)\begin{psmallmatrix}-1&1\\-r&r^2\end{psmallmatrix}
(C_2,\kappa_2)^{\mathsf T}\).
Solving the coefficient equations gives
\begin{equation}\label{eq:detuning}
 \begin{pmatrix} C_2\\ \kappa_2\end{pmatrix}
  =J_*\begin{pmatrix}A^2\\B^2\end{pmatrix},\ %
 J_*=
 \begin{pmatrix}
 (1+r)/8 & -(239+177r)/28\\
 (22+21r)/16 & -(169+107r)/28
 \end{pmatrix}.
\end{equation}
These are polynomial identities in \(A,B\), so both
coordinate axes are included.

For the variational equation the quadratic parameter term is \(p_2=(b_2,\kappa_2)\), with
\(b_2=C_2/2+\langle e\Lambda e\rangle\) by \eqref{eq:speed}.
For the approximation \((e+w_2,p_0+p_2)\) the entire degree-two
term of \(\mathcal R-b\) vanishes: its nonconstant part
vanishes by \eqref{eq:initial-state}, and
\(\langle Q_2(e)\rangle=\langle e\Lambda e\rangle\)
by \(C_0-\kappa_0q_{e_i}=1/q_{e_i}\).
Consequently \(W(\mathcal R-b)\) has the same cubic
carrier coefficients as \(\mathcal R-b\).
By \eqref{eq:detuning} these vanish. This transfers the
cubic carrier cancellation to \(G(e+w_2,p_0+p_2)\)
through \eqref{eq:equivalence}.

\begin{remark}\label{rem:germ}
Among holomorphic solutions of \(G=0\) near \((A,B)=(0,0)\)
with \((\eta,p)=(0,p_0)\) there and \(Q(\eta-e)=\eta-e\),
the Taylor coefficients are uniquely determined. At degree \(n\ge2\),
the new complementary coefficient \(w_n\) occurs as
\(M_{\rm flat}w_n\), while the new parameter coefficient of
degree \(n-1\) acts on \(e\) only in the carrier equations.
The complement equation first determines \(w_n\). The carrier
equations then determine the parameter coefficient through
\(\diag(A,B)M_{\rm c}^0\), since multiplication by either amplitude
is injective on formal power series and \(M_{\rm c}^0\) is invertible.
Thus any two such analytic germs agree. This argument concerns
analytic dependence on the pair of prescribed amplitudes.
\end{remark}

\subsection{Explicit constants for the nonlinear equation}
\label{sec:integrated-nonlinear}

Assume \(0\le\rho\le1\), and take the profile and all
profile directions in this subsection to have mean zero.
Use the coefficient algebra \(\mathcal W_\rho^j\) from
Section~\ref{sec:formulation}. For \(s=\|\eta\|_{X_\rho^j}\)
one has
\[
 \|\eta\|_{\mathcal W_\rho^j},
 \|\Lambda\eta\|_{\mathcal W_\rho^j},
 \|D\eta\|_{\mathcal W_\rho^j}\le2s .
\]
The corresponding \(Y_\rho^j\) bounds, and the bound for
\(\|D^2\eta\|_{Y_\rho^j}\), are at most \(s\).
These follow from \(1+|q|\le2(1+q^2)\) and
\(|q|(1+|q|)\le2(1+q^2)\).

For \(s\le2^{-6}\), set \(Z=J-1=2\Lambda\eta+
(\Lambda\eta)^2+(D\eta)^2\). In \(\mathcal W_\rho^j\)
we have \(\|Z\|\le5s<1/8\).
The binomial series, majorized by the scalar expansions of
\((1-z)^{-\nu}\), give
\begin{alignat*}{2}
 \|J^{-1/2}\|,\ \|J^{-3/2}\|&\le2,\ &
 \|J^{-1/2}-1\|&\le\|Z\|,\\
 \|J^{-1/2}-1+Z/2\|&\le\|Z\|^2,\ &
 \|J^{-3/2}-1\|&\le3\|Z\|.
\end{alignat*}
For example the first derivative majorants of the two
powers on \(0\le z\le1/8\) are at most \(1,3\), and the
second derivative majorant of \((1-z)^{-1/2}\) is at most
\(2\).
Writing \(uJ^{-1/2}-1\) as
\(\Lambda\eta-Z/2+(\Lambda\eta)(J^{-1/2}-1)
 +(J^{-1/2}-1+Z/2)\) gives
\(\|uJ^{-1/2}-1\|\le39s^2\).
Also \(\|vJ^{-1/2}-v\|\le10s^2\).
It follows that the capillary gradient differs from
\(-D^2\eta\) by at most \(2^6s^2\) in \(Y_\rho^j\).
The two nonlinear gravity terms
\(\eta\Lambda\eta+\Lambda(\eta^2)/2\) cost at most \(2s^2\),
using \(|q_{\ell+k}|\le |q_\ell|+|q_k|\).
Thus, for \(|p-p_0|_1\le1\) and \(M_p=1-2b\Lambda-\kappa D^2\),
\begin{align}
 \|G-M_p\eta\|_{Y_\rho^j}&\le2^7s^2,\ %
 \|G\|_{Y_\rho^j}\le7s+2^7s^2\le1,\notag\\
 G_b&=-2\Lambda\eta,\ %
 \|G_\kappa+D^2\eta\|_{Y_\rho^j}\le2^6s^2,\ %
 \|G_p\|_{\ell^1\to Y_\rho^j}\le2s .
 \label{eq:integrated-gradient-majorants}
\end{align}

The Taylor bound we need retains the affine dependence of \(G\)
on \(p\). At \(\|\eta\|_{X_\rho^j}\le2^{-8}\),
\(\|h\|_{X_\rho^j}\le2^{-8}\), and \(|p-p_0|_1\le1\),
Cauchy estimates in unit complex state directions, with radius
\(2^{-8}\) about \(\eta+t h\) for \(0\le t\le1\), give
\(\|D_\eta^2G[\xi,\xi]\|_{Y_\rho^j}\le2^{17}\|\xi\|_{X_\rho^j}^2\)
and
\(\|D_\eta G_p[\xi]\|_{\ell^1\to Y_\rho^j}\le2^8\|\xi\|_{X_\rho^j}\).
On these circles the state norm is at most \(3\cdot2^{-8}<2^{-6}\),
so \eqref{eq:integrated-gradient-majorants} bounds both functions
by one. Splitting the remainder into its fixed-\(p\) state part
and \((G_p(\eta+h)-G_p(\eta))\pi\) yields
\begin{equation}\label{eq:integrated-affine-remainder}
 \|G(\eta+h,p+\pi)-G(\eta,p)
       -D_\eta G(\eta,p)h-G_p(\eta,p)\pi\|_{Y_\rho^j}
 \le 2^{16}\|h\|_{X_\rho^j}
                    \bigl(\|h\|_{X_\rho^j}+|\pi|_1\bigr).
\end{equation}

\subsection{The cubic initial approximation}

Let \(a\) denote the radius of the amplitude bidisc, and take
suprema over \(|A|,|B|<a\).
The profile \(e=A\cos\theta_1+B\cos\theta_2\) satisfies
\(\|e\|_{X_1^2}\le20\exp(1)a<60a\).
The four coefficients of \(w_2\) in the finite detuning calculation
give
\[
 \|w_2\|_{X_1^2}
 \le 81\bigl(10+9/4+35/4+6\bigr)a^2<2^{12}a^2 .
\]
Here \(81\) bounds the common angular weight \(9\exp(2)\).
In the order of the detuning table, the directional weights
are \(5,9,4+2r,4-2r\), and the absolute cosine coefficients
are bounded by \(2,1/4,5/4,3\) times \(a^2\).

Use the normalized quadratic detunings \(C_2,\kappa_2\)
in the coefficient identity \eqref{eq:detuning}, and put
\[
 p_2=(b_2,\kappa_2),\ %
 b_2=C_2/2+\langle e\Lambda e\rangle,\ %
 \langle e\Lambda e\rangle=(A^2+rB^2)/2 .
\]
This conversion is required because the iteration uses \(b\).
The displayed detuning matrix gives
\(|C_2|\le20a^2,\ |b_2|\le12a^2,\ |\kappa_2|\le16a^2\),
so \(|p_2|_1\le2^6a^2\).

Let \(G_2\) be the quadratic part of \(G(\eta,p_0)\).
Equation \eqref{eq:integrated-gradient-majorants} implies
\(\|G_2(\eta)\|_{Y_\rho^j}\le2^7\|\eta\|_{X_\rho^j}^2\).
For a unit state direction \(\xi\),
\([G(z\xi,p_0)-M_{\rm flat}z\xi]/z^2\) is holomorphic
and bounded by \(2^7\) on \(|z|\le2^{-6}\).
Summing the Cauchy bounds for its nonconstant Taylor terms gives
\[
 \|G(\eta,p_0)-M_{\rm flat}\eta-G_2(\eta)\|_{Y_\rho^j}
       \le 2^{14}\|\eta\|_{X_\rho^j}^3
 \ \text{for }\|\eta\|_{X_\rho^j}\le2^{-7}.
\]
The polarization of \(G_2\) has bilinear norm at most \(2^8\).
For \(\eta_{(2)}=e+w_2\) and \(a\le2^{-16}\), use
\(M_{\rm flat}w_2=-G_2(e)\) and
\(\|\eta_{(2)}\|_{X_1^2}\le2^6a\).
Then
\begin{align*}
 &\|G(\eta_{(2)},p_0)\|_{Y_1^2}
 \le 2^9\|e\|_{X_1^2}\|w_2\|_{X_1^2}
       +2^7\|w_2\|_{X_1^2}^2
       +2^{14}\|\eta_{(2)}\|_{X_1^2}^3
 \le2^{33}a^3,\\
 &\|G(\eta_{(2)},p_0+p_2)\|_{Y_1^2}
 \le2^{34}a^3 .
\end{align*}
The second line uses \(\|G_p\|\le2\|\eta_{(2)}\|_{X_1^2}\)
to include the parameter correction.

The homogeneous cubic part \(F_3\) of
\(G(\eta_{(2)},p_0+p_2)\) has no carrier entries.
Indeed recovering \(C\) from \(b\) gives \(C=C_0+C_2+O(a^3)\).
The degree-two part of \(\mathcal R-b\) vanishes including its
mean, because \(\langle Q_2(e)\rangle=\langle e\Lambda e\rangle\)
by the flat dispersion identities.
Multiplication by \(W=I+O(a)\) in the variational identity
therefore does not change the degree-three carrier residual,
which the detuning calculation cancels. Since \(G\) has mean
zero, \(F_3=QF_3\). Its support has \(|\ell|_1\le3\).
In terms of the Bernoulli Taylor polynomials of the detuning
calculation, this finite coefficient is
\[
 F_3=Q\bigl[Q_3(e)+\mathrm d Q_2(e)[w_2]\bigr].
\]
The parameter contributions at this order are scalar or carrier
modes and disappear under \(Q\).
Along a unit amplitude ray the quotient of
\(G(\eta_{(2)},p_0+p_2)\) by the cube of the ray variable
is holomorphic and bounded by \(2^{34}\) on radius \(2^{-16}\).
Its constant term defines \(F_3\), so
\(\|F_3\|_{Y_1^2}\le2^{34}a^3\).
The nonconstant tail of the quotient costs at most
\(2^{34}\cdot2^{17}a\), for \(a\le2^{-17}\), by the same
Cauchy sum as above.

Set \(w_3=-M_{\rm flat}^{-1}F_3\) on this finite support.
For any such complementary mode both distances from
\(|q_\ell|\) to \(1,r\) are at least \(1/(4r)\),
by the quadratic-integer bound applied to an index shifted
by the appropriate signed carrier. Hence
\(|m_0(q_\ell)|\ge2^{-6}\), and the graph weight is below
\(2^5\). This gives \(\|w_3\|_{X_1^2}\le2^{45}a^3\).
The polynomials \(w_2,w_3\) preserve the two axis conditions
and the half-period symmetries by covariance and the diagonal
nature of the flat inverse. Thus we start the iteration at
\[
 \eta_0=e+w_2+w_3,\; p^{(0)}=p_0+p_2 .
\]
For \(a\le2^{-54}\), on the segment
\(\eta_{(2)}+\tau w_3,\ p^{(0)}\), \(0\le\tau\le1\),
the sum of the state norm and the parameter displacement
is less than
\(60a+(2^{12}+2^6)a^2+2^{45}a^3<61a\).
Integrating \eqref{eq:quantitative-phase-hessian}
along this segment, and using \(M_{\rm flat}w_3=-F_3\),
gives the following bound on the initial residual:
\begin{equation}\label{eq:integrated-cubic-residual}
 r_0=\|G(\eta_0,p^{(0)})\|_{Y_1^2}
   \le(2^{51}+61\cdot2^{55})a^4<2^{61}a^4 .
\end{equation}

\subsection{The quantitative bidisc iteration}
\label{sec:integrated-explicit-closure}

All norms of amplitude-dependent quantities in this
subsection are supremum norms on the fixed bidisc.
Take \(L=2^{14}\) and keep the trial bound
\(\|w\|_{X_\rho^2}+|p-p_0|_1\le La^2\)
as a sum of the two suprema, \(1/2\le\rho\le1\).
The normalized phases in the preceding construction obey
\begin{alignat*}{2}
 \|\eta\|_{X_\rho^2}+|p-p_0|_1&\le65a,\ &
 \mu&\le(65+2\sqrt2L)a<2^{16}a,\\
 \sum_i\|\mathcal A\psi_i\|_{Y_\rho^0}&\le4r_f/a,\ &
 r_f&=\|G\|_{Y_\rho^2}.
\end{alignat*}
Here we use \eqref{eq:schwarz-amplitude} and the boundedness
of \(\partial_{\theta_i}\colon X_\rho^2\to X_\rho^1\).
Proposition~\ref{prop:quantitative-phase} applies since
\(a\le2^{-54}\) gives \(\mu\le2^{-38}\).
For \(0<d\le\rho\), its bounds \eqref{eq:quantitative-phase-inverse} give
\begin{equation*} \|R_Q\|_{Y_\rho^0\to X_{\rho-d}^0}\le2^{23}d^{-2},\ %
 \|R_Q\|_{Y_\rho^0\to X_{\rho-d}^2}\le2^{29}d^{-4},\ %
 \|\mathcal E\|_{X_\rho^0\to Y_\rho^0}\le2^{21}r_f/a .
\end{equation*}

From \eqref{eq:integrated-gradient-majorants} and the prescribed
carrier coefficients,
\[
 \|QG_p\|_{\ell^1\to Y_\rho^0},\
 \|P_{\rm c}G_p-\operatorname{diag}(A,B)M_{\rm c}^0\|_{1\to1}
      \le2^{21}a^2 .
\]
The bounds follow by adding at most \(2La^2\) from the
complementary linear terms to at most
\(2^6(2^7a)^2\) from the nonlinear capillary column.
The two cosine outputs have \(\ell^1\) extraction
norm at most one on \(Y_0^0\). The flat multiplier has no
entry from \(Q\) to those outputs. Thus
\(\|P_{\rm c}\mathcal A Q\|_{X_0^0\to\ell^1}\le2^{17}a\)
by \eqref{eq:quantitative-phase-hessian}.
Evaluating \(R_Q\) at width zero for the finite outputs
costs at most \(2^{25}\) because \(\rho\ge1/2\). It gives
\(\|P_{\rm c}\mathcal A Q R_Q\|_{Y_\rho^0\to\ell^1}\le2^{42}a\).
Therefore
\[
 \|S_{\rm c}-\operatorname{diag}(A,B)M_{\rm c}^0\|_{1\to1}
        \le2^{22}a^2,\ |f_{\rm c}|_1\le2r_f .
\]
Division row by row costs at most \(2/a\) in the summed
norms. The divided matrix is within \(2^{23}a\) of \(M_{\rm c}^0\).
Since \(\|(M_{\rm c}^0)^{-1}\|_{1\to1}\le8\), its inverse norm is
at most \(16\). In the state correction
\(h=-R_Q(Qf+QG_p\pi)\) we have
\(\|QG_p\pi\|_{Y_\rho^0}\le2^{27}a r_f\le r_f\).
Using an angular width loss \(d/2\) for \(h\) gives
\begin{equation*} |\pi|_1\le64r_f/a,\ %
 \|h\|_{X_{\rho-d/2}^2}\le2^{34}d^{-4}r_f .
\end{equation*}
The divided equations and the auxiliary inverse preserve
the axis conditions and the half-period symmetries. Their real
structure also preserves real profiles and parameters at
real amplitudes.

The linear residual after correction is \(\mathcal E h\). The bounds
for \(\mathcal E\) and \(h\) give a \(Y_{\rho-d}^2\) norm
of at most \(2^{59}a^{-1}d^{-6}r_f^2\).
The two angular weights are bounded by \(16d^{-2}\)
when the width decreases from \(\rho-d/2\) to \(\rho-d\), using
\((1+n)e^{-\tau n}\le \tau^{-1}\) with
\(n=|\ell|_1\) and \(\tau=d/2\le1\).
Combining this with the Taylor remainder
\eqref{eq:integrated-affine-remainder} and the correction
bounds for \(h\) and \(\pi\) gives
\begin{equation*} r_{\rm new}\le N(a)d^{-8}r_f^2,\ N(a)=2^{84}+2^{60}/a .
\end{equation*}
The first term of \(N(a)\) comes from the quadratic state term,
and the second includes both the mixed term and the defect.

Take \(\rho_j=1/2+2^{-j-1}\) and \(d_j=2^{-j-2}\), and
let \(r_j\) be the supremum of the residual norm in \(Y_{\rho_j}^2\)
at step \(j\) over the amplitude bidisc.
Lemma~\ref{lem:width-ledger}, with \(\Delta=1/2\), gives
\(s_{j+1}\le s_j^2\) for
\(s_j=N(a)2^{24+8j}r_j\) whenever the step is valid.
By \eqref{eq:integrated-cubic-residual},
\[
 s_0\le S(a):=2^{169}a^4+2^{145}a^3<2^{-16}
 \ \text{for }a\le2^{-54}.
\]
Thus \(r_j\le r_0\,2^{-8j}S(a)^{2^j-1}\).
The correction estimates and the geometric sums give
\begin{align*}
 &\sum_{j\ge0}\|h_j\|_{X_{\rho_j-d_j/2}^2}
        \le2^{104}a^4<a^2,\ %
 |\pi_0|_1\le2^{67}a^3\le2^{13}a^2,\\
 &\sum_{j\ge1}|\pi_j|_1\le2^{67}a^3 S(a)/255<a^2 .
\end{align*}
For the state sum use
\(2^{42}r_0\sum_{j\ge0}2^{-4j}\).
For the parameter tail use \(S(a)^{2^j-1}\le S(a)\)
for \(j\ge1\).
The norms of the initial \(w\) and \(p-p_0\), together
with their corrections, are bounded in units of \(a^2\) by
\[
 2^{12}+2^6+1+1+2^{13}+1=12355<2^{14}.
\]
The same estimates apply to partial sums. They keep each
next state in the trial ball, and the bound on the current
correction keeps its Taylor segment within the analytic
ball assumed in \eqref{eq:integrated-affine-remainder}.

The corrections converge in the supremum norm on the amplitude
bidisc with values in \(X_{1/2}^2\times\C^2\). The limit is
holomorphic and solves \(G=0\) by continuity and the residual
bound. This gives the family on the bidisc of radius \(2^{-54}\).
At \(A=B=0\) the height vanishes by axis independence and
the zero-mean convention. Differentiating the two carrier
equations in their respective amplitudes at zero gives
\(1-2b(0)q_{e_i}+\kappa(0)q_{e_i}^2=0\), \(i=1,2\).
Here \(G_p(0,p)=0\) and the derivatives of the prescribed
carrier cosines have coefficient one. Hence \(p(0)=p_0\).
The flat symbol has no complementary zeros, so the
degree-one complementary term vanishes. The analytic
germ of Remark~\ref{rem:germ} therefore identifies the
construction on each smaller bidisc with the restriction
of this family.

Restoring gravity, the conformal profile extends holomorphically to
\(|\Im\theta|_\infty<1/2\) and satisfies the graph-norm estimate,
for every \(0<a\le a_*\),
\begin{equation}\label{eq:main-certified-ball}
 \sup_{|A|,|B|<a}\!
 \left(\|\eta-e\|_{X_{1/2}^2}
       +\frac{|b-b_0|+|\kappa-\kappa_0|}{g}\right)
 \le 2^{14}a^2 .
\end{equation}

\subsection{Amplitude symmetries and the exact Taylor coefficients}

Evenness of speed and tension in each amplitude was observed
numerically in \cite[\S4.1]{wz21}. For the analytic family
the symmetry follows from the half-period translations
in \cite[Eq.~(2.18)]{wz23}.
For \(s\in\{0,\pi\}^2\), put
\(\tau_s f(\theta)=f(\theta+s)\) and
\(\sigma_i=e^{is_i}\).
Under \(a_i\mapsto\sigma_i a_i\) the covariant profile
\(\tau_s\eta\) has normalized phases
\(\sigma_i\tau_s\psi_i\). In the displaced-column
construction both the amplitude and phase column of
carrier \(i\) at offset \(h\) obtain the coordinate sign
\(\sigma_i e^{ih\cdot s}\) in addition to \(\tau_s\).
These signs commute with \(\mathcal D\) and do not affect
any comparison of \(|\tau_h|\). The defect and auxiliary
inverse transform by the same conjugations. In the
carrier equations the \(i\)-th row sign \(\sigma_i\)
cancels after division by the changed \(a_i\).
The initial approximation has this translation symmetry.
It is preserved at each step and gives at the limit
\begin{equation}\label{eq:amplitude-sign}
 \eta(\sigma_1 A,\sigma_2 B)=\tau_s\eta(A,B),
 \ p(\sigma_1 A,\sigma_2 B)=p(A,B).
\end{equation}

At \((A,B)=(0,0)\) the profile is independent of both
angles and mean zero, so it vanishes. Differentiating
\(G=0\) at the origin in each amplitude, noting that
\(G_p(0,p)=0\), forces the two flat dispersion relations
at \(p(0,0)\) because the respective carrier coefficient
of the derivative is one. Hence \(p(0,0)=p_0\).
The same equations on the complement show
\(\partial_A\eta(0,0)=\cos\theta_1\) and
\(\partial_B\eta(0,0)=\cos\theta_2\).
By \eqref{eq:amplitude-sign}, the parameters are even
in each amplitude. The Taylor expansion at the origin
therefore yields, for \(s=|A|+|B|\) tending to zero,
\begin{equation}\label{eq:profile-asymptotic}
 \eta=e-M_{\rm flat}^{-1}G_2(e)+O_{X_{1/2}^2}(s^3),
 \ p=p_0+O(s^2).
\end{equation}
The profile and parameter corrections to the cubic approximation
are \(O(a^4)\) and \(O(a^3)\), respectively, on the
bidisc of radius \(a\). Thus \(w_2\) is the exact quadratic
profile coefficient and \(p_2\) is the exact quadratic
parameter coefficient. In physical units \eqref{eq:detuning}
gives the leading quadratic term of \((C-C_0,\kappa-\kappa_0)\)
after multiplication by \(g\).

\begin{remark}
At an exact mixed profile satisfying the phase factorization theorem,
let \(\Pi_N\) project onto any \(N\) offsets, retaining all four
coordinates at each offset. Let \(\mathcal D_N\) denote the
restriction of \(\mathcal D\) to those coordinates. The Schur
form in the phase basis restricts to
\(\mathcal D_N(\Pi_N M\Pi_N)\mathcal D_N\).
The flat inverse is bounded on each such restriction, so the
same perturbation estimate bounds the inverse of the divided
matrix uniformly in \(N\). The two outer divisions cost two
angular derivatives in total. This statement concerns restrictions
after eliminating the full far block.
\end{remark}

\subsection{Intensity coordinates and waves at fixed surface tension}
\label{sec:intensity-map}

We return to physical units. By \eqref{eq:amplitude-sign},
\(p\) is even in each of \(A\) and \(B\). The recovered squared
speed \(C=2b-2g\langle\eta\Lambda\eta\rangle\) has the same
symmetries because the mean of \(\eta\Lambda\eta\) is invariant
under angle translation. Write \(I_1=A^2\), \(I_2=B^2\).
The convergent Taylor series, which contain only even powers
of each amplitude, therefore define a holomorphic map
\[
 \mathcal P(I_1,I_2)=(C,\kappa)
\]
on a complex intensity bidisk about the origin.
The intensity expansion is
\[
 \mathcal P(I)=
 \begin{pmatrix} C_0\\\kappa_0\end{pmatrix}
 +g J_* I+O(|I|^2),
\]
with \(J_*\) as in \eqref{eq:detuning}.
In particular,
\[
 \det \mathrm d\mathcal P(0)
     =g^2\frac{11926+8361r}{448}>0 .
\]
Holomorphy gives
\(\mathrm d\mathcal P(I)=gJ_*+O(|I|)\) on a smaller
intensity bidisk. The analytic inverse function theorem
gives local analytic parameter coordinates near zero.
On a sufficiently small convex real box, the integral of
\(\mathrm d\mathcal P-gJ_*\) along the segment between two
points has operator norm smaller than half the least
singular value of \(gJ_*\), times the length of that segment.
Together with the upper operator bound this proves
uniform bi-Lipschitz estimates on the box.

In these coordinates
\(\partial_{I_1}\kappa(0)>0>\partial_{I_2}\kappa(0)\).
In particular, the level \(\kappa=\kappa_0\) contains the
analytic curve
\[
 I_2=\frac{7(22+21r)}{4(169+107r)}I_1+O(I_1^2)
\]
by the implicit function theorem. Both intensities are
strictly positive when \(I_1>0\) is sufficiently small. The
limiting ratio \(B(A)/A\) on the positive branch is the square
root of the displayed coefficient.
The derivative of \(C\) along the curve at zero is
\(\det\mathrm d\mathcal P(0)/\partial_{I_2}\kappa(0)<0\).
Thus both carriers can be present at fixed resonant surface
tension, with speed varying along this curve.
For every sufficiently close fixed value of \(\kappa\)
on either side of \(\kappa_0\), positive intensities are
obtained by restricting the parameter map to a ray
\((I_1,I_2)=(s,\lambda s)\), \(s>0\). Choose two positive
values of \(\lambda\) on opposite sides of the displayed
slope. The derivatives of \(\kappa\) in \(s\) then have
opposite signs at zero. The one-variable inverse function
theorem on the corresponding ray yields the prescribed value.

\paragraph{A certified interval at the resonant tension.}
Set \(a=a_*\), \(R=a^2\), \(L=2^{14}\). In the intensity
bidisc the analytic function \((\kappa-\kappa_0)/g\) has
supremum at most \(LR\) by \eqref{eq:main-certified-ball}.
Write its expansion as
\[
 \alpha I_1-\gamma I_2+P(I_1,I_2),\ %
 \alpha=(22+21r)/16,\ \gamma=(169+107r)/28 .
\]
Here \(3<\alpha<4\) and \(11<\gamma<12\).
For \(0\le I_2\le I_1\le R/4\), the coefficient bounds
\(LR^{1-d}\) from Cauchy's estimate at each degree \(d\ge2\)
give
\[
 |P|\le 8L I_1^2/R,\ %
 |\partial_{I_2}P|\le16L I_1/R .
\]
Indeed the generating sums at \(x=I_1/R\) are
\(\sum_{d\ge2}(d+1)x^d=x^2(3-2x)/(1-x)^2\)
for the first estimate and
\(\sum_{d\ge2}d(d+1)x^{d-1}/2=(1-x)^{-3}-1\)
for the second. If \(0<I_1\le R/(64L)\), then
\(|P|\le I_1/8\) and \(|\partial_{I_2}P|\le1/4\).
The linear part is greater than \(3I_1/2\) at \(I_2=I_1/8\)
and less than \(-3I_1/2\) at \(I_2=I_1/2\).
The exact tension equation is strictly decreasing in
\(I_2\) on this interval. Its root therefore satisfies
\(I_1/8<I_2<I_1/2\). Taking square roots gives the mixed branch for
\(0<A\le 2^{-64}\), with \(A/(2\sqrt2)<B(A)<A/\sqrt2\).

\section{Reconstruction in physical coordinates}\label{sec:reconstruction}

Let \((\eta,p)\) be the solution of \(G=0\) from
Section~\ref{sec:iteration}, and choose the positive speed
\(c=\sqrt C\) by \eqref{eq:speed}. We reconstruct the free
surface and pressure using the conformal map of
\cite[\S4.2]{wz21} and \cite[Appendix B]{wzgraph}, then estimate
the two physical Fourier coefficients. We first work in the
frame translating at speed \(c\). On the closure of the lower
half-plane \(\C_-=\{w\in\C:\operatorname{Im}w<0\}\) write
\(w=\alpha+i\beta\) and set
\begin{equation*} z(w)=w+2i\sum_{q_\ell<0}\widehat\eta_\ell e^{iq_\ell w}.
\end{equation*}
Since \(\eta\) is real, the boundary values are
\[
 z(\alpha)=\alpha+(H\eta)(K\alpha)+i\eta(K\alpha),
 \ z'(\alpha)=u(K\alpha)+iv(K\alpha).
\]
At every real amplitude in the certified bidisc,
\(\|\Lambda\eta\|_{Y_0^0}\le(1+r)a_*+2^{14}a_*^2<4a_*\)
by \eqref{eq:main-certified-ball}. Reality gives
\(\|z'-1\|_{L^\infty(\overline{\C_-})}\le\|\Lambda\eta\|_{Y_0^0}<1\),
since the negative frequencies account for half of the
absolute Fourier sum. The estimate also gives \(\|W-I\|_{Y_0^0\to Y_0^0}
\le2\|\Lambda\eta\|_{Y_0^0}<1\).
The same reconstruction applies to a real exact profile with
\(C>0\) and these graph and Bernoulli invertibility bounds.
Section~\ref{sec:posterior} checks them at the prescribed
unequal amplitudes.
Integration along the straight segment between \(w_1,w_2\) in the
closed half-plane yields
\[
 |z(w_1)-z(w_2)|\ge
 (1-\|z'-1\|_\infty)|w_1-w_2|.
\]
Thus \(z\) is injective there and conformal in \(\C_-\). The
horizontal boundary derivative is \(u>0\), so the boundary
image is a graph. The difference \(z-w\) is bounded, and the
image of the open half-plane contains points arbitrarily
far below the graph. By injectivity it is disjoint from the
graph. It is open and relatively closed in the lower component:
a convergent sequence below the graph has bounded preimages,
and any limit of those preimages lies in the open half-plane.
Connectedness of that component proves that \(z\) maps onto
the fluid domain below the graph.

\subsection{Velocity and pressure on the translated domain}
\label{sec:translated-domain}

Denote the graph parametrized by \(z(\alpha)\) by
\(y=Y_0(\xi)\), \(\xi=\Re z(\alpha)\). The coordinate
\(\xi=x-ct\) follows the travelling wave. The complex
velocity potential in the moving frame, pulled back to the
half-plane, is \(-cw\). The corresponding lab potential
profile on the unshifted domain \(y_0<Y_0(\xi)\) is
\begin{equation*} \Phi_0(\xi,y_0)=c\,[\xi-\Re z^{-1}(\xi+i y_0)] .
\end{equation*}
It is bounded and harmonic. In fact \(z-w\) is bounded,
and absolute convergence of the derivative series gives
\(z'(w)\to1\) uniformly as \(\Im w\to-\infty\).
Thus the lab velocity tends uniformly to zero at depth.
At the boundary the relative velocity has squared modulus
\(C/J\); its stream function is constant there since
\(\Im(-cw)=0\) for \(w\) real.

Set
\[
 s_0=\frac{C/2-b}{g}=-\langle\eta\Lambda\eta\rangle,\ %
 z_{s_0}(w)=z(w)+is_0 .
\]
Write \(y\) for the upward vertical coordinate and
\(\mathbf e_x=(1,0)\) for the physical horizontal unit vector.
The domain at time \(t\) is \(\Omega(t)=\{(x,y):y<Y(t,x)\}\), with
\(Y(t,x)=Y_0(x-ct)+s_0\). On this domain define the
potential and fluid pressure by
\begin{equation}\label{eq:translated-physical-fields}
 \begin{split}
 \Phi(t,x,y)&=\Phi_0(x-ct,y-s_0),\\
 P_{\rm fl}(t,x,y)
   &=b-g(y-s_0)-\tfrac12|\nabla\Phi(t,x,y)-c\mathbf e_x|^2\\
   &=C/2-gy-\tfrac12|\nabla\Phi(t,x,y)-c\mathbf e_x|^2 .
 \end{split}
\end{equation}
The argument \(y-s_0\) belongs to the domain of
\(\Phi_0\) by the definition of \(Y\). The surface remains
a streamline in the relative flow, giving the kinematic
boundary condition. Its curvature is invariant under the
translation, and \(\mathcal R=b\) yields
\(P_{\rm fl}=-\kappa\mathcal K\) at its boundary.
Because \(\Phi_t=-c\,\partial_x\Phi\), expanding the square
in \eqref{eq:translated-physical-fields} gives
\begin{equation}\label{eq:lab-bernoulli-zero}
 \Phi_t+\tfrac12|\nabla\Phi|^2+gy+P_{\rm fl}=0
 \ \text{in }\Omega(t).
\end{equation}
Harmonicity gives incompressibility, and taking the
gradient of \eqref{eq:lab-bernoulli-zero} gives the
interior Euler momentum equation.

The bounded harmonic extension of the surface potential
is unique. At fixed \(t\), pull back any difference of
two bounded continuous extensions with equal trace by
\(w\mapsto ct+z_{s_0}(w)\). Its odd reflection across the
real line is bounded and harmonic on the plane, hence
zero by Liouville's theorem. Thus \(\Phi\) in
\eqref{eq:translated-physical-fields} is the extension
used in the Dirichlet--Neumann operator \(G_{\rm DN}(Y)\).
This operator sends the trace \(\psi\) to the outward normal
derivative multiplied by \(\sqrt{1+Y_x^2}\). In particular
\[
 G_{\rm DN}(Y)\psi=\Phi_y-Y_x\Phi_x,\ %
 \psi_x=\Phi_x+Y_x\Phi_y,\ %
 \psi_t=\Phi_t+\Phi_yY_t
\]
follow from the normal derivative and the chain rule.
The kinematic and dynamic boundary conditions, together
with \eqref{eq:lab-bernoulli-zero}, therefore give
\begin{align*}
 Y_t &=G_{\rm DN}(Y)\psi,\\
 \psi_t&=-gY-\tfrac12\psi_x^2
 +\frac{\big(G_{\rm DN}(Y)\psi+Y_x\psi_x\big)^2}{2(1+Y_x^2)}
 +\kappa\partial_x\left(\frac{Y_x}{\sqrt{1+Y_x^2}}\right).
\end{align*}
This reconstruction applies to both
Theorems~\ref{thm:main} and \ref{thm:posterior}.

\subsection{The two physical Fourier--Bohr coefficients}

For a spatial profile \(f\), its Fourier--Bohr coefficient
at wave number \(q\) is the mean
\[
 \widehat f_{\rm B}(q)=\lim_{L\to\infty}\frac1{2L}
          \int_{-L}^{L} f(x)e^{-iqx}\,dx .
\]
Define the torus map \(\Theta(\theta)=\theta+K(H\eta)(\theta)\)
modulo \(2\pi\). The Jacobian determinant is
\(\det \mathrm d_\theta\Theta=1+\Lambda\eta=u>0\)
by the matrix determinant lemma. It is homotopic to the
identity and hence has degree one. Since it is a local
diffeomorphism on the compact torus, it is a degree-one
covering and thus a real-analytic diffeomorphism. The physical
torus profiles are
\begin{equation*} Y_*=\eta\circ\Theta^{-1}+s_0,\ %
 \psi_*=c(H\eta)\circ\Theta^{-1}.
\end{equation*}
Since \(\Theta(K\alpha)=K\operatorname{Re}z(\alpha)\)
modulo \(2\pi\), the physical height and potential trace satisfy
\[
 (Y,\psi)(t,x)=(Y_*,\psi_*)\bigl(K(x-ct)\bigr).
\]
The physical mean correction agrees with
\cite[Remark~2.1]{wz23}. The height \(\eta\) has zero
conformal mean. The physical mean uses the Jacobian \(u\)
and equals \(\langle\eta u\rangle+s_0\langle u\rangle
=\langle\eta\Lambda\eta\rangle+s_0=0\).
Evaluating \(\Phi_0\) on \(z(\alpha)\) identifies \(\psi_*\)
as the torus profile of the trace of \(\Phi\) in
\eqref{eq:translated-physical-fields}.
The mean of \(\psi_*\) is zero because \(H\eta\) has
zero mean and \(\langle(H\eta)D(H\eta)\rangle=0\).
The constant \(s_0\) has zero Fourier coefficient at every
\(\ell\ne0\). For those indices, changing variables by
\(\Theta\) and integrating by parts with \(D\) gives
\begin{equation}\label{eq:physical-bohr}
 \widehat{Y_*}_\ell
 =\left\langle \eta u\,e^{-i\ell\cdot\theta-iq_\ell H\eta}\right\rangle
 =\frac{1}{i q_\ell}
    \left\langle D\eta\,e^{-i\ell\cdot\theta-iq_\ell H\eta}\right\rangle .
\end{equation}
For either carrier the integral in \eqref{eq:physical-bohr}
defines a holomorphic function of the amplitudes on
the complex bidisc. We use the integral to continue
the coefficient from real amplitudes.
If \(a_i=0\), the integrand apart from \(e^{-i\theta_i}\)
is independent of \(\theta_i\), so the coefficient vanishes.
Its quotient by \(a_i\) is holomorphic and has value \(1/2\)
at the origin by \eqref{eq:profile-asymptotic}. It is also
even in each amplitude: translating by \(s\in\{0,\pi\}^2\)
in \eqref{eq:amplitude-sign} multiplies the \(\ell\)-th
coefficient by \(e^{i\ell\cdot s}\). Thus the physical
coefficients at the two carriers are
\[
 A\bigl(\tfrac12+O(A^2+B^2)\bigr),\ %
 B\bigl(\tfrac12+O(A^2+B^2)\bigr)
\]
as the amplitudes tend to zero.

\paragraph{Uniform carrier bounds.}
For \(0<a\le a_*\), equation \eqref{eq:main-certified-ball}
gives in unweighted Fourier norm
\[
 \|\eta\|_{Y_0^0},\ \|H\eta\|_{Y_0^0}\le3a,\ %
 \|D\eta\|_{Y_0^0}=\|\Lambda\eta\|_{Y_0^0}\le4a.
\]
These estimates hold on the complex bidisc. They follow by
adding the bounds of the two cosine carriers and the
complement estimate \(2^{14}a^2\le a\).
In particular \(|\langle\eta\Lambda\eta\rangle|\le12a^2\).
Thus \eqref{eq:speed} and \eqref{eq:main-certified-ball}
give the physical bounds on the real bidisc,
\begin{equation*} g\le c^2\le3g,\; g/2\le\kappa\le g.
\end{equation*}
For each carrier
\(a_i\), subtract the expression with \(H\eta\) removed
in \eqref{eq:physical-bohr}. Then
\[
 \left|\widehat{Y_*}_{e_i}-\frac{a_i}{2}\right|
 \le \|D\eta\|_\infty\,\|H\eta\|_\infty
          e^{|q_{e_i}|\|H\eta\|_\infty}\le24a^2 .
\]
The difference vanishes on \(a_i=0\). The quotient bound
\eqref{eq:schwarz-amplitude} sharpens the estimate to
\(24a|a_i|\). Since \(24a_*<1/8\), this proves
\(\frac38|a_i|\le|\widehat{Y_*}_{e_i}|\le\frac58|a_i|\)
uniformly, even as either amplitude tends to zero.

The Fourier series of \(Y_*\) converges absolutely. For its
restriction along \(Kx\)
termwise averaging gives \(\widehat{Y_*}_\ell\) at \(q=q_\ell\),
since \(q_\ell=q_k\) implies \(\ell=k\). The frequency module
is the additive group generated by the frequencies with nonzero
coefficients. When both physical carriers are nonzero, this is
exactly \(\Z+r\Z\). Any spatial period \(L\) must then satisfy
\(e^{iL}=e^{irL}=1\), which forces \(L=0\).
At fixed \(x\), the coefficient corresponding to time
frequency \(-c q_\ell\) acquires only the nonzero phase factor
\(e^{iq_\ell x}\). The time module is
\(-c(\Z+r\Z)\) and the same two-carrier argument excludes
a nonzero time period.

\subsection{Time quasiperiodicity of the surface state}
\label{sec:banach-orbit}

For each integer \(m\ge0\), let
\(E_m=C_b^m(\R;\R^2)\), with norm
\(\|f\|_{E_m}=\sum_{j=0}^m\|\partial_x^j f\|_\infty\).
For any wave from Theorem~\ref{thm:main} or
Theorem~\ref{thm:posterior} with two nonzero physical carrier
coefficients, define the phase map by
\begin{equation*} \mathcal U_m\colon\T^2\longrightarrow E_m,\ %
 \mathcal U_m(\varphi)(x)=(Y_*,\psi_*)(Kx+\varphi).
\end{equation*}
This map is real analytic in the Banach norm. In fact,
write \(F_*=(Y_*,\psi_*)\). Its real analyticity on the compact
torus gives a complex strip of some width \(\sigma>0\) on
which its Fourier series converges normally on smaller strips.
For every \(0<\sigma'<\sigma\), the series
\[
 \sum_{\ell\in\Z^2}
       \widehat F_{*,\ell}e^{i q_\ell x+i\ell\cdot\varphi}
\]
converges normally in the complexification of \(E_m\) on
\(|\Im\varphi|_\infty\le\sigma'\):
the \(j\)-th \(x\)-derivative multiplies a coefficient by
\((iq_\ell)^j\), and the exponential margin between two
strip widths absorbs each of these finitely many polynomial
factors.

With \(\omega=-cK=(-c,-cr)\), the full surface state is
\begin{equation*} (Y,\psi)(t,\cdot)=\mathcal U_m(\omega t).
\end{equation*}
The frequency vector is nonresonant, since
\(\ell\cdot\omega=-cq_\ell\ne0\) for
\(\ell\in\Z^2\setminus\{0\}\). This representation
gives time quasiperiodicity in the Banach-space sense used
in the introduction of
\cite{berti}. The two nonzero Bohr coefficients of the
first component of \(\mathcal U_m(\varphi)\) acquire the
factors \(e^{i\varphi_1}\) and \(e^{i\varphi_2}\).
Consequently \(\mathcal U_m\) is injective on \(\T^2\).
Every initial phase \(\varphi\) also gives the Euler
trajectory \(\mathcal U_m(\varphi+\omega t)\). Indeed
translation of \(\eta\) in the torus angles preserves
the variational equation, and the horizontal map for the
translated profile is \(\tau_{-\varphi}\circ\Theta\circ
\tau_\varphi\), where \(\tau_\varphi(\theta)=\theta+\varphi\).
The physical traces therefore translate by the same
phase. This argument applies to the analytic family and
to the fixed-amplitude wave of Section~\ref{sec:posterior}.
\begin{corollary}
\label{cor:physical-amplitudes}
Physical cosine coefficients at \(1,r\) can be prescribed
independently in the real box of radius \(2^{-56}\). Moreover the leading
matrix of the parameter map in Section~\ref{sec:intensity-map}
is the same in the squared physical cosine coefficients.
\end{corollary}

\begin{proof}
Let \(\beta_i=2\widehat{Y_*}_{e_i}\).
These coefficients are real because \(H\eta\) is odd
and hence the torus change of coordinates is odd.
The proof above gives
\(\beta_i=a_i v_i(A^2,B^2)\), with \(v_i\) holomorphic and
\(v_i(0,0)=1\). The map \((A,B)\mapsto(\beta_1,\beta_2)\)
has identity derivative at the origin and a local analytic
inverse. It preserves the two axes and each nonzero real
carrier for small amplitudes. For the physical intensities
\(\widetilde I_i=\beta_i^2\), the relation
\(\widetilde I_i=I_i v_i(I)^2\) again has identity derivative
at zero. Thus changing from \(I\) to \(\widetilde I\)
leaves the linear term in the physical parameter map
unchanged.

For the explicit physical radius take \(a=a_*\) and
\(E(A,B)=(\beta_1,\beta_2)-(A,B)\).
The preceding bounds give \(\sup|E|_\infty\le48a^2\).
Cauchy's estimate on the half-radius bidisc gives
\(\|{\rm d}E\|_{\infty\to\infty}\le192a<3/4\).
For a target \(\beta^*\) with \(|\beta^*|_\infty\le a/4\),
the map \((A,B)\mapsto\beta^*-E(A,B)\) is a contraction of
the closed half-radius bidisc into itself, since
\(a/4+48a^2\le7a/16\). A real target yields a real amplitude
pair. The relative estimate
\(|\beta_i|\ge(1-48a)|a_i|\) places every preimage in the
certified bidisc inside this contraction domain.
Thus the real physical cosine box of radius \(2^{-56}=a/4\)
is attained.
\end{proof}

\section{The periodic axes and the secondary Bloch modes}
\label{sec:secondary}

Wilkening and Zhao \cite[\S3]{wz23} locate secondary
bifurcations by a signed singular-value test on periodic Bloch
fibers. After rescaling the periodic wave number to one, the
zero contour issuing from the flat resonance of our \(A=0\)
axis appears in \cite[\S4.2, Fig.~12(a)]{wz23}.
The crossings below identify the periodic profiles reached
as one amplitude vanishes. At each crossing an eigenvalue
of the steady Hessian passes through zero.
For the spectrum of the time evolution at periodic deep-water
gravity waves, see \cite{bmv}.
We describe the axis \(B=0\), working with \(g=1\)
after division of the parameters by \(g\).

In the one-angle even space, with first cosine coefficient
\(A\), the periodic Bernoulli multiplier on \(|m|\ge2\)
is \((|m|-1)(\kappa_0|m|-1)\) at the flat resonance.
Its directional analytic inverse and the implicit function
theorem give the higher modes as analytic functions of
\(A,C,\kappa\). The remaining carrier equation divided by
\(A\) has \(C\)-derivative \(-1\) at the base point. Thus
the periodic Stokes family is \(\eta_A(\kappa)\), with
\(C_A(\kappa)=1+\kappa+O(A^2)\) and
\(\eta_A(\kappa)=A\cos\theta_1+O(A^2)\).
Set \(b_A(\kappa)=C_A(\kappa)/2+
\langle\eta_A(\kappa)\Lambda\eta_A(\kappa)\rangle\).

The second Fourier index \(n\) labels fibers of the periodic
Hessian. On the \(n=1\) fiber, a vector is
\(e^{i\theta_2}w(\theta_1)\) with physical frequencies
\(m+r\), \(m\in\Z\). At \(A=0\), \(w\equiv1\) gives the eigenvalue \(1-r+\kappa(r^2-r)\), crossing zero at \(\kappa_0\).
Within this fiber the modes with \(m\ne0\) are separated
from the flat roots, and the multiplier grows quadratically
in \(|m|\). On those modes the flat inverse is bounded
from \(Y_\rho^0\) to \(X_\rho^0\). The analytic implicit
function theorem therefore solves the eigenvalue equation in
these spaces, with the constant Fourier coefficient of
\(w\) set to one. The derivative \(r^2-r\ne0\) gives a unique simple
crossing \(\kappa_*(A)\) near \(\kappa_0\) for each small \(A\).
Conjugation followed by joint reflection preserves this fiber
equation; combining the \(n=1\) eigenvector with the reflected
\(n=-1\) vector gives a real even kernel vector \(\phi_A\)
with unit second cosine coefficient and
\(\phi_A=\cos\theta_2+O(A)\).

The restriction \(\eta(A,0)\) is periodic by axis invariance,
and therefore lies on the periodic branch \(\eta_A(\kappa)\).
To identify its parameter, set \(v_A=\partial_B\eta(A,0)\).
Parameter parity gives \(\partial_Bp(A,0)=0\), while
\eqref{eq:amplitude-sign} gives
\(v_A(\theta_1,\theta_2+\pi)=-v_A(\theta_1,\theta_2)\).
The periodic Hessian preserves the second-index fibers,
so the differentiated mean-zero equation implies the full
kernel equation \(\mathcal A v_A=0\).
Its \(n=1\) component has a nonzero carrier coefficient, hence
the parameter is the simple crossing \(\kappa_*(A)\).

At \(\kappa=\kappa_*(A)\), take the phase vectors
\(-\sqrt2\,\partial_{\theta_1}\eta(A,0)/A\) and
\(-\sqrt2\,\partial_{\theta_2}v_A\).
They are exact kernel vectors, the second by commutation of
the periodic Hessian with \(\partial_{\theta_2}\).
They are close to the flat sine vectors since
\(\eta(A,0)=A\cos\theta_1+O(A^2)\) and
\(v_A=\cos\theta_2+O(A)\).
Section~\ref{sec:complex-phase} gives the exact complement
inverse with zero defect. The difference \(v_A-\phi_A\)
has no carrier coefficients and is in the complement kernel,
so it vanishes. In particular, for fixed small real \(A\ne0\),
the full quasiperiodic branch has the analytic expansion
\[
 \eta(A,B)=\eta_A(\kappa_*(A))+B\phi_A+O_A(B^2),
 \ %
 p(A,B)=\bigl(b_A(\kappa_*(A)),\kappa_*(A)\bigr)+O_A(B^2).
\]
On the axis \(A=0\) the corresponding argument uses the
integer multiples of \(r\) for the periodic fiber and the
\(q=1\) Bloch mode for the crossing. At zero amplitude
its eigenvalue is \(1-1/r+\kappa(1-r)\), again with
nonzero derivative in \(\kappa\).

\section{Certification at the prescribed unequal amplitudes}
\label{sec:posterior}

We prove Theorem~\ref{thm:posterior} with the gravity
normalization \(g=1\) and amplitudes \(A=1/800\),
\(B=9/10000\). We use the variational equation
\eqref{eq:energy}, the norms of Section~\ref{sec:formulation},
and the phase coordinates of Section~\ref{sec:phase-factorization}.
We estimate the auxiliary inverse and the linearization defect
throughout the ball centred at \((\eta_6,p_6)\) defined below.

\subsection{The two decimal centers and their residual}
\label{sec:posterior-center}

The supplement specifies two centers \((\eta_N,p_N)\) as
finite cosine profiles and parameter pairs \(p_N=(b_N,\kappa_N)\)
with exact decimal entries. Here \(N=6\) indexes the center
for the operator estimates, and \(N=12\) indexes the initial
iterate. Write \(C_N=2b_N-2\langle\eta_N\Lambda\eta_N\rangle\)
for the squared speed reconstructed from a center.
Solving the finite-dimensional Bernoulli equations gives the
trial profiles. We treat the archived decimals as exact inputs
and use Arb ball arithmetic to enclose the full variational
residual. The bounds are
\begin{equation}\label{eq:post-centers}
 \begin{gathered}
 \|G(\eta_{12},p_{12})\|_{Y_{1/2}^2}<1.2600\cdot10^{-29},
 \ %
 \|\eta_{12}\|_{X_{1/2}^2}<0.034964,\\
 \|\eta_{12}-\eta_6\|_{X_{1/4}^2}+|p_{12}-p_6|_1
       <2.677812\cdot10^{-16}.
 \end{gathered}
\end{equation}
The last comparison sums the exact coefficient differences on
the union of the two supports.

To enclose the residual, we sample the following functions
on the two-angle grid:
\(\eta u,\eta^2,uJ^{-1/2},vJ^{-1/2}\).
Their Fourier coefficients, combined with the multipliers in
the gradient of \eqref{eq:energy}, give \(G\).
An analytic supremum \(B_F\) for one of these functions on
the strip of angular width \(s\) bounds the alias error on a
\(K_{\rm grid}\times K_{\rm grid}\) grid at \(\ell\) by
\[
 B_F\sum_{j\in\mathbb Z^2\setminus\{0\}}
          e^{-s|\ell+K_{\rm grid}j|_1}.
\]
The verifier sums this geometric series in the two coordinates.
It computes the actual grid coefficients by two one-dimensional
Fourier matrix products in Arb. If \(B_j\), \(j=0,1\), denotes the
sum of the absolute cosine coefficients with weight
\(|q_\ell|^j e^{s|\ell|_1}\), the four strip suprema are bounded by
\[
 B_0(1+B_1),\ B_0^2,\ %
 (1+B_1)(1-2B_1-2B_1^2)^{-1/2},\ %
 B_1(1-2B_1-2B_1^2)^{-1/2}.
\]
The positive denominator also selects the analytic square-root
branch. At \(N=12\), \(s=3\) gives \(|J-1|<0.117302\).
The certificate uses a \(96\times96\) grid at 384-bit
working precision, with all retained coefficients
\(|\ell|_\infty\le38\). Outside this square the profile
coefficient vanishes. The strip estimates give
\(|\widehat G_\ell|\le(c_0+c_1|\ell|_1)e^{-s|\ell|_1}\),
where \(c_0\) is the bound for \(\eta u\) and \(c_1\)
is \(r\) times the sum of the other three bounds with
the prefactors \(1/2,|\kappa|,|\kappa|\).
The weighted exterior sum is bounded by summing the terms
\[
 4m(1+m)^2(c_0+c_1m)e^{-(s-\rho)m},\ m\ge39,
\]
with ratio at most \(e^{-(s-\rho)}(1+1/39)^4\).
This gives the full residual in \eqref{eq:post-centers}.

\subsection{Uniform inverse enclosures on the trial ball}
\label{sec:posterior-inverse}

For \(1/16\le\rho\le1/4\) we use the ball
\begin{equation}\label{eq:post-ball}
 \|\eta-\eta_6\|_{X_\rho^2}+|p-p_6|_1\le10^{-15}
\end{equation}
in the space of real, mean-zero, jointly even profiles with
the prescribed amplitudes. The near intervals have radius
\(\delta=1/8\). Matrix norms below are the
weighted row and column norm \eqref{eq:phase-matrix-norm}
with \(j=0\). A graph norm uses the extra weight
\(\langle q\rangle^2\) on a directional graph variable.
Coefficient checks use the widest width \(\rho=1/4\)
unless a narrower width is specified. A bound at the widest
width also applies at smaller widths.

\paragraph{Far inverse.}
Let \(D_0\) be the flat far multiplier, \(V=D_{\rm f}-D_0\),
\(J_0=|D_0|^{1/2}\), and write \(W_q(q)=\langle q\rangle\)
for the symbol of the diagonal weight \(W_q\). The flat multiplier satisfies
\(\sup_{\rm far}\langle q\rangle^2/|m_0(q)|<105\).
One bounds the ratio at \(1-\delta,r-\delta,r+\delta\)
using monotonicity on the two outer intervals and using
the endpoint minimum of \((x-1)(r-x)\) and the maximum
of \(1+x^2\) on the middle interval. At the center the
certified symmetric preconditioning bounds are
\begin{equation}\label{eq:post-far-neumann}
 \max\bigl\{
   \|J_0^{-1}VJ_0^{-1}\|,
   \|W_qJ_0^{-1}VJ_0^{-1}W_q^{-1}\|
 \bigr\}<0.189433 .
\end{equation}

To obtain them, split the Hessian perturbation into its
first variation at the two carriers and a remainder. For
a shift \(\sigma\in\{1,-1,r,-r\}\), use the signed
carrier coefficient \(a_\sigma=A/2\) for \(|\sigma|=1\)
and \(a_\sigma=B/2\) for \(|\sigma|=r\). The first variation
from the input frequency \(q\) to \(q+\sigma\) is
\[
 a_\sigma\bigl[
 |\sigma|+|q+\sigma|+|q|
 -\kappa_0|\sigma|(q+\sigma)q
 -\kappa_0\sigma((q+\sigma)|q|-|q+\sigma|q)
 \bigr].
\]
The far-region computation uses Arb intervals of length
\(1/1024\) covering \([-8,8]\). Each interval contributes
the upper sum of the four possible entries times
\[
 \frac{\max\{1,W_q(q+\sigma)/W_q(q),W_q(q)/W_q(q+\sigma)\}}
 {\sqrt{|m_0(q+\sigma)m_0(q)|}}
\]
and the common angular factor \(e^{1/4}\).
An input or output wholly in a near tube is omitted. For
a boundary cell the divisor uses the larger of the Arb
lower bound and the conditional far bound
\(\langle q\rangle^2/105\) at the applicable argument.
For \(|q|>8\) the two physical frequencies have the same
sign and both moduli exceed \(6\). The leading weighted
sum is then at most \(12e^{1/4}(A+B)\), using
\(|m_0(x)|\ge x^2/3\) and the frequency ratio at most
\(1.25\). The leading symmetric bound is below \(0.075760571\).

The remaining Hessian coefficient bound in the
graph-to-output norm is less than \(0.001082587\).
Write \(\mathcal W_\rho=\mathcal W_\rho^0\) for the coefficient
algebra in Section~\ref{sec:formulation}. At the center put
\(s_1=\Lambda\eta_6\), \(s_*=\|s_1\|_{\mathcal W_\rho}
=\|D\eta_6\|_{\mathcal W_\rho}\), and \(Z=2s_*+2s_*^2\).
Then \(Z\) bounds \(\|J-1\|_{\mathcal W_\rho}\), and
\(F_2=15Z^2/[8(1-7Z/6)]\) bounds the binomial tail
of degree two and higher in \(J^{-3/2}\). The remainders in
\(u^2J^{-3/2}-(1-s_1),\,v^2J^{-3/2},\,uvJ^{-3/2}-v\)
are bounded by
\[
 2s_*^2+\tfrac32(2s_*+s_*^2)Z+(1+s_*)^2F_2,\ %
 s_*^2(1+\tfrac32Z+F_2),\ %
 s_*\{s_*+(1+s_*)(\tfrac32Z+F_2)\},
\]
respectively. Adding the noncarrier profile and parameter
terms and using
\(|q_lq_k|/\langle q_k\rangle^2\le1+|q_{l-k}|/2\)
gives the stated remainder. Its symmetrically preconditioned
bound is at most \(105\) times this graph-to-output bound.
Use \(W_q/\sqrt{|m_0|}\le\sqrt{105}\) on the two sides
for the conjugated estimate, its transpose for the opposite
conjugation, and the geometric mean in rows and columns
for the raw estimate. The sum is bounded by
\(0.075760571+105(0.001082587)=0.189432206\), which
gives \eqref{eq:post-far-neumann}.

To transfer the estimate from the center to
\eqref{eq:post-ball}, write
\(\Delta V=V(\eta,p)-V(\eta_6,p_6)\).
The Hessian envelope below gives
\(\|\Delta V W_q^{-2}\|\le 2^{11}10^{-15}\)
in the weighted row-and-column matrix norm. Since the
far factors \(W_q,J_0\) are diagonal, the exact identity is
\[
 W_q J_0^{-1}\Delta V J_0^{-1}W_q^{-1}
       =(W_qJ_0^{-1})(\Delta V W_q^{-2})(W_qJ_0^{-1}).
\]
Both outer factors have norm at most \(\sqrt{105}\).
For the raw preconditioned norm, the opposite conjugation
is the adjoint of the displayed one. Each raw entry is
the geometric mean in absolute value of the entries in
the two conjugations. Cauchy--Schwarz in each weighted
row and each weighted column gives the same bound.
Thus on \eqref{eq:post-ball} both norms in
\eqref{eq:post-far-neumann} are at most
\begin{equation*} 0.189433+105\cdot2^{11}\cdot10^{-15}
       =0.18943300021504<0.19 .
\end{equation*}
With \(\mathcal L_{\rm f}=\operatorname{sgn}(D_0)+J_0^{-1}VJ_0^{-1}\),
the inverse is \(D_{\rm f}^{-1}=J_0^{-1}\mathcal L_{\rm f}^{-1}J_0^{-1}\).
The Neumann bound for \(W_q\mathcal L_{\rm f} W_q^{-1}\) and
the identity
\(W_q^2D_{\rm f}^{-1}=(W_qJ_0^{-1})(W_q\mathcal L_{\rm f} W_q^{-1})^{-1}
(W_qJ_0^{-1})\)
give the graph bound
\begin{equation*} \|W_q^2D_{\rm f}^{-1}\|\le105/(1-0.19)<130 .
\end{equation*}
The raw Neumann bound gives the corresponding Schur
term bound \(\|J_0^{-1}L_{\rm f}\|^2/(1-0.19)\).
\paragraph{The near block and projection by \(Q\).}
In the notation of the phase proof, write
\(\widehat\Phi^*\mathcal A\widehat\Phi
=\mathcal D M_{\rm u}\mathcal D+E_{\rm u}\)
and \((I-Q)\widehat\Phi=\Xi\mathcal D\).
The center checks, on the entire lattice of offsets, give
\begin{equation}\label{eq:post-direct}
 \|M_{\rm u}-M^0\|<6.5180\cdot10^{-5},\ %
 \|\Xi\|_{\rm graph}<2.456\cdot10^{-15},\ %
 \|T-T^0\|<0.031131.
\end{equation}
The raw matrix norm of \(\widehat\Phi\) is below \(8\).
The Fourier support of each unshifted column \(f_i\)
satisfies \(|q_\ell|>1/6\).
Hence in the shifted form \eqref{eq:y-shifted-form} each
directional factor is affine for shifts \(|t|\le1/8\).
For shifts \(s,t\) on the test and trial columns and
\(d=h-k\), the whole pairing is the \(d\)-th coefficient of
\(H_{00}+sH_{10}+tH_{01}+stH_{11}\).
Here the \(H_{ij}\) are extracted by convolution in
\eqref{eq:y-shifted-form}, using
\(\Lambda_t f=\Lambda f+t\operatorname{sgn}(q)f\) and
\(D_t f=Df+itf\) on these columns.
When subtracting a trial phase residual the test shift is
\(s-t=q_d\). On frequencies \(|q_\ell|<2\delta\) it
can cross zero, and the absolute correction to the affine
symbol is at most \(2\delta\). If a crossing occurs, both
\(|s|,|t|>1/24\). Thus factors \(32\) and \(1024\)
bound the contribution of the sign change after one and two divisions.
The other distinct-offset entries use
\(|s|^{-1}\le2/|q_d|\) when \(|t|\le|s|\).
The resulting tail is summed with one extra angular weight.
At a common offset, \(s=t\) and \(d=0\). Subtracting
the unshifted value removes the constant term. Reflection
removes the linear term. The divided entry is therefore
the zero Fourier coefficient of \(H_{11}\). The near-block
calculation uses a degree-four
binomial polynomial for \(\kappa J^{-3/2}\), with a
tail below \(7.388\cdot10^{-10}\) in \(Y_{1/4}^1\).
The code sums the retained coefficients at every
\(0<|q_d|<2\delta\), and bounds the remaining convolution
tail by the algebra norm. For \(\Xi\) it sums the finite
phase-support contributions at the five forbidden rows,
including the division by \(q_h\) and the output graph
weight. This proves \eqref{eq:post-direct}.

The following continuity bounds transfer the center
calculations to \eqref{eq:post-ball}, including phases
with infinite Fourier support. Here \(\Delta\) denotes the
change from \((\eta_6,p_6)\) to a trial point, and
\(d_{\rm tr}=\|\Delta\eta\|_{X_\rho^2}+|\Delta p|_1\)
denotes the distance from that center. Put
\(d_{\rm ph}=d_{\rm tr}+\sum_i\|\Delta\psi_i\|_{X_\rho^1}
\le2^{12}d_{\rm tr}\).
On the ball \(|b|,|\kappa|<1\), and the norms of
\(\eta,u-1,v\) in \(\mathcal W_\rho\) with the
additional angular weight \(1+|\ell|_1\) are below
\(1/16\).
They give \(\|\Delta J\|\le8d_{\rm tr}\), and the
absolute binomial majorant bounds the change of
\(\kappa J^{-3/2}\) by \(34d_{\rm tr}\).
The absolute sum of the Hessian coefficient norms
is at most \(8\), and its change is at most
\(2^8d_{\rm tr}\). The symbol inequality
\(\langle q_l\rangle\langle q_k\rangle
\le\langle q_k\rangle^2(1+|q_{l-k}|)\)
and the Lipschitz bound of \(|q+t|\) give shifted
envelopes at most \(64\) and changes at most
\(2^{11}d_{\rm tr}\), in \(Y_\rho^1\) after dividing
by the input graph weight. The latter includes
the first divided difference in the shift.

The maximum \(X_\rho^1\) norm of the four unshifted
columns is below \(11.026\) at the center. The phase
difference bound above then gives \(11.026+2^{12}10^{-15}<12\)
on the trial ball.
Using the raw column bound \(8\), the amplitude part of
the divided matrix changes by at most \(2^{21}d_{\rm ph}\)
by the product rule. For the phase off-diagonal entries
the change of the convolution envelope after one division
is at most
\((12^2\,2^{11}+2\cdot12\cdot64)d_{\rm ph}\)
in \(Y_\rho^1\). The displacement divisor from
\eqref{eq:phase-difference-small-divisor}, both
orientations and both phase types give a bound
\(2^{22}d_{\rm ph}\) for this part. For the diagonal
phase entries, the remainder of \(\Lambda_t\psi_i\)
after the affine part is \(t^2 Z_i\), with
\(\|Z_i\|\le4\|\psi_i\|_{X_\rho^1}\) and
\(\|\Delta Z_i\|\le4d_{\rm ph}\).
The three capillary factors in the Taylor product are
\(uD\psi_i-v\Lambda\psi_i\),
\(iu\psi_i-v\operatorname{sgn}(q)\psi_i\), and
\(-vZ_i\). Their norms are below \(16\) and their
changes below \(128d_{\rm ph}\). The six terms in the
divided capillary remainder therefore change by at most
\(6(34\cdot16^2+4\cdot128\cdot16)d_{\rm ph}\);
the gravity and \(b\) terms add at most \(2^{12}d_{\rm ph}\).
Summing the two phase types gives \(2^{18}d_{\rm ph}\)
for this block. These estimates prove
\(\|\Delta M_{\rm u}\|\le2^{23}d_{\rm ph}\).
Division on a forbidden row gives
\(\|\Delta\Xi\|_{\rm graph}\le16d_{\rm ph}\), by
\eqref{eq:diophantine} and
\(|q_h|^{-1}\le2(1+|c-h|_1)\) there.
On \eqref{eq:post-ball} we obtain
\begin{equation*} \|M_{\rm u}-M^0\|<10^{-4},\ %
 \|\Xi\|_{\rm graph}<7\cdot10^{-11},\ %
 \|T\|,\|T^{-1}\|<2.
\end{equation*}
The last inequality uses the flat basis norm
\(\sqrt2 e^{1/4}<1.82\), \eqref{eq:post-direct}, and
the very small change in the phase columns.

\paragraph{Bounds for the Schur complement.}
For the linearly divided columns \(L\) in
\eqref{eq:phase-columns}, the center certificate gives
\[
    \|P_{\rm f}L\|<0.072280,\ %
    \|J_0^{-1}P_{\rm f}L\|<0.109110.
\]
This check uses the strong form corresponding to the
shifted Hessian \eqref{eq:y-shifted-form}. On a finite
input column whose frequencies retain their signs under the
shift, the strong form is
\(H_0+tH_1+t^2H_2+\Lambda_t(K_0+tK_1)\),
computed by multiplication and directional differentiation.
For the shifted output multiplier the verifier bounds
each possible sign and uses
\(\big||q_l+t|-|q_l|\big|\le |t|\) on a crossing
output. The local offsets \(\pm e_i\) are always near
and are excluded. For a remaining far output at offset
\(l\) the lower distances to the two roots are
\[
 d_c(l)=\max\{\delta,\ |q_l|-\delta-c,\ c-|q_l|-\delta\},
       \ c=1,r.
\]
The preconditioned factor thus costs at most
\((\kappa_0d_1(l)d_r(l))^{-1/2}\).
The sum over the four column envelopes and all
displacements bounds both matrix sums.
For the discarded capillary series, the absolute
envelope contribution is bounded by
\(6\tau(\|u\|_{\mathcal W_\rho}+\|v\|_{\mathcal W_\rho})^2
 \sum_i\|f_i\|_{X_\rho^0}\),
where \(\tau\) is the binomial tail in the coefficient
algebra \(\mathcal W_\rho\). The preconditioned estimate costs at most
\(11\) times this contribution, since
\(\sup_{\rm far}|m_0|^{-1/2}<11\).

The common shifted envelopes above give
\(\|\Delta L\|\le2^{19}d_{\rm tr}\) and \(\|L\|\le2^{12}\).
Thus \(L_{\rm f}=P_{\rm f}(L-\mathcal A\Xi)\) satisfies
the following bounds throughout the trial ball:
\[
 \|L_{\rm f}\|<0.073,\ %
 \|J_0^{-1}L_{\rm f}\|<0.110 .
\]
The bound \(\|\Xi\|_{\rm graph}<7\cdot10^{-11}\)
makes the correction from deleting the forbidden coordinates
smaller than \(10^{-6}\) in the normalized block.
The far normalized contribution is at most
\(0.110^2/(1-0.19)\). Hence
\(\|M-M^0\|<0.016\) and \(\|M^{-1}\|<24\),
since \(\|(M^0)^{-1}\|<13\) at \(\delta=1/8\)
by \eqref{eq:y-phase-flat}.
The leading four Hessian entries give an off-diagonal
far/near graph-to-output bound \(9e^{1/4}(A+B)\)
by the explicit stencil, \(|\sigma|\le r\) and
\(2|q|/(1+q^2)\le1\).
Adding \(0.001083+2^{11}d_{\rm tr}\) gives less than
\(0.027\) for each of these two cross blocks.
The bound \(\|W_q^2D_{\rm f}^{-1}\|<130\) then gives
a factor less than five when forming the right-hand side
of the near equation and when recovering the far component.
Each signed detuning inverse with half of a width loss
\(d\) costs at most \(1.05/d\) by
\eqref{eq:diophantine}. The near directional graph factor is less than four.
For \(0<d\le\rho\) the auxiliary inverse satisfies
\begin{equation}\label{eq:post-aux-inverse}
 \|R_Q\|_{Y_\rho^0\to X_{\rho-d}^0}\le2^{14}d^{-2},
 \ %
 \|R_Q\|_{Y_\rho^0\to X_{\rho-d}^2}\le2^{20}d^{-4}.
\end{equation}
The second estimate uses the first with half the loss
and the remaining half for the two angular weights.

For \(\mathfrak r=\|G\|_{Y_\rho^2}\) we have
\(r_*=\sum_i\|\mathcal A\psi_i\|_{Y_\rho^0}
\le1600\mathfrak r\) by \eqref{eq:covariance}.
The direct, forbidden-row, and far contributions to the
defect \(E\) have bounds
\(16 r_*,\,2\|\Xi\|r_*,\,130(2\cdot0.073r_*+r_*^2)\).
With \(\mathfrak r\le10^{-15}\), their sum is at most
\(36 r_*\). The two inverse basis factors give the
physical defect
\begin{equation}\label{eq:post-error}
       \|\mathcal E\|_{X_\rho^0\to Y_\rho^0}
                  \le2^{19}\mathfrak r .
\end{equation}

\subsection{The equations for the two parameter corrections}

Use the carrier Schur matrix of
Section~\ref{sec:iteration}, with the auxiliary
complement \(L_Q=Q\mathcal A Q-\mathcal E\).
The first bound below holds throughout \eqref{eq:post-ball}.
The other two bounds require the additional condition
\begin{equation}\label{eq:post-residual-gate}
 \mathfrak r=\|G(\eta,p)\|_{Y_\rho^2}\le10^{-15}.
\end{equation}
On these respective domains we have
\begin{equation}\label{eq:post-border}
 \|QG_p\|_{\ell^1\to Y_\rho^0}<2^{-14},
 \ %
 \|P_{\rm c}\mathcal A Q R_Q\|_{Y_\rho^0\to\ell^1}<1,
 \ %
 \|S_{\rm c}^{-1}\|_{\ell^1\to\ell^1}<2^{12}.
\end{equation}
At the center \((\eta_6,p_6)\), choose finite trial vectors
\(v_j\) and \(w_i\) to make the complement residuals
\(Q\mathcal A Qv_j+QG_{p_j}\) and
\(Q\mathcal A Qw_i-Q\mathcal A c_i\) small, respectively.
Here \(G_{p_j}\) is the column for \(p_j=b,\kappa\), in
that order, and \(c_i=\cos\theta_i\) is the carrier test function.
The archived trial vectors are read as exact decimals.
The interval calculation groups the residual terms by
their outer multipliers as \(F_0+\Lambda F_1+DF_2\),
where the three \(F_i\) are assembled from products of trial
and profile coefficients and their first derivatives.
It uses a \(72\times72\) Arb grid and the Fourier
alias bound at strip width two for the three factors,
then sums through square cutoff thirty and adds the
geometric exterior bound as in the residual calculation.
The resulting data at \(\rho=1/4\) are
\[
 \begin{array}{c|cc}
 &X_\rho^0\text{ norm}&
                \text{full complement residual in }Y_\rho^0\\ \hline
 v_b       &0.000294&5.851\cdot10^{-15}\\
 v_\kappa  &0.000350&5.375\cdot10^{-13}\\
 w_1       &0.049819&3.635\cdot10^{-13}\\
 w_2       &0.030612&5.051\cdot10^{-13}
 \end{array}
\]
as upper bounds. The two center \(QG_p\) column norms are
below \(3.333\cdot10^{-5},3.961\cdot10^{-5}\).
For the carrier rows of \(P_{\rm c}\mathcal A Q\) on
\(X_0^0\), applying the same exterior coefficient bounds
to \(\mathcal A c_i\) gives center bounds \(0.000927318\)
and \(0.001287934\). From the ambient Hessian
graph-to-output envelope, the cosine-normalized rows
change by at most \(2\cdot2^{11}10^{-15}\) on
\eqref{eq:post-ball}, so their bounds there are
\(0.000928\) and \(0.001288\).
The columns \(P_{\rm c}(G_{p_j}+\mathcal A v_j)\)
form a matrix in the two cosine coordinates. It has the
following decimal entries up to errors below \(10^{-17}\).
\[
 \begin{pmatrix}
 -0.002500052309426593 & 0.001250060883630667\\
 -0.002545604629531253 & 0.001800024794187176
 \end{pmatrix}.
\]

For transfer to \eqref{eq:post-ball}, the Hessian
and parameter column graph-to-output changes are
bounded by \(2^{10}d_{\rm tr}\). For the latter use
\(G_b=-2\Lambda\eta\) and
\(G_\kappa=P_0[\Lambda(uJ^{-1/2})-D(vJ^{-1/2})]\).
The coefficient algebra bounds
\(\|\Delta J\|\le5d_{\rm tr}\) and
\(\|\Delta J^{-1/2}\|\le10d_{\rm tr}\) here suffice.
Thus the first bound in \eqref{eq:post-border} holds.
For \(z=R_QQf\), symmetry of \(L_Q\) gives the
exact carrier identity
\[
 [P_{\rm c}\mathcal A Q z]_i
     =2(w_i,Qf)+2(Q\mathcal A c_i-L_Qw_i,z).
\]
The factor two is the cosine normalization.
The verified dual residual changes by at most
\(2^{10}d_{\rm tr}\|w_i-c_i\|_{X_\rho^0}
+10^{-7}\|w_i\|_{X_\rho^0}\), using
\eqref{eq:post-error} on \eqref{eq:post-residual-gate}.
Since \(\|R_Q\|_{Y_\rho^0\to X_0^0}\le2^{22}\)
by \eqref{eq:post-aux-inverse}, the two carrier
row bounds obtained by this identity sum to less than
\(0.24\). Finally the exact auxiliary response
\(-R_QQG_{p_j}\) differs from \(v_j\) in \(X_0^0\)
by at most \(2^{22}\) times the verified residual
plus the profile and defect terms
\(2^{10}d_{\rm tr}(1+\|v_j\|)+10^{-7}\|v_j\|\)
with the same factor. Applying the carrier row
norms and including the center rounding error
gives an entrywise difference below \(2.1\cdot10^{-7}\)
from the displayed matrix.
The resulting matrix has determinant of absolute
value greater than \(1.316\cdot10^{-6}\) and inverse
column sums below \(3302\), proving \eqref{eq:post-border}.

\subsection{Convergence and physical values}

Use the auxiliary correction \eqref{eq:carrier-correction}.
The two-dimensional equation for \(\pi\) uses the carrier
evaluations at width zero. The profile correction \(h\) is
evaluated at width \(\rho-d/2\).
From \eqref{eq:post-border} and \eqref{eq:post-aux-inverse},
\[
 |\pi|_1\le2^{14}\mathfrak r,\ %
 \|h\|_{X_{\rho-d/2}^2}\le 2^{25}d^{-4}\mathfrak r .
\]
The unmatched linear term is \(\mathcal E h\).
The second half of the width loss to add the angular
weights costs at most \(16d^{-2}\), so \eqref{eq:post-error}
bounds this term by \(2^{48}d^{-6}\mathfrak r^2\).

For the nonlinear remainder the local bound at the
present size is \(16\|h\|^2+6\|h\||\pi|_1\),
with \(\|h\|=\|h\|_{X_{\rho-d/2}^2}\).
To verify it, use the submultiplicative
\(Y_\rho^2\) weight multiplied by \(1+|q|\).
When \(\|\eta\|_{X_\rho^2}\le1/16\),
the norms of \(u,v\) there sum to at most \(37/32\),
and \(\|J-1\|\le345/2048\).
The binomial majorants for \(J^{-1/2},J^{-3/2},J^{-5/2}\)
are \(11/10,4/3,8/5\).
From \(D_\eta J[h]=2u\Lambda h+2vDh\),
\(D_\eta^2J[h,h]=2((\Lambda h)^2+(Dh)^2)\), and
\((1+|q|)|q|\le(5/4)\langle q\rangle^2\),
the capillary gradient has second derivative at
most \(28\|h\|^2\) and first derivative at most \(6\|h\|\)
without the coefficient \(\kappa\).
The gravity second derivative contributes \(4\|h\|^2\);
the \(b\)-column first derivative contributes \(2\|h\|\).
The map is affine in \(p\).
For \(|\kappa|\le1\) this proves the claimed remainder,
and the full new residual obeys
\[
             \mathfrak r_{\rm new}
                    \le2^{55}d^{-8}\mathfrak r^2 .
\]

Take \(\rho_j=1/16+(3/16)2^{-j}\) and
\(d_j=(3/32)2^{-j}\). By \eqref{eq:post-centers}, the
initial point \((\eta_{12},p_{12})\) belongs to
\eqref{eq:post-ball} at \(\rho_0=1/4\) and satisfies
\(\mathfrak r_0<1.26\cdot10^{-29}\), hence
\eqref{eq:post-residual-gate}. Lemma~\ref{lem:width-ledger}
gives \(s_{j+1}\le s_j^2\) on an admissible step, with
\[
 s_j=2^{55}(32/3)^8\,2^{8(j+1)}\mathfrak r_j,
 \ s_0<0.01948.
\]
In particular \(\mathfrak r_j\le\mathfrak r_0\,2^{-8j}
s_0^{2^j-1}\). The correction estimates on all steps
reached so far give the partial-sum bounds
\begin{align*}
 &\sum_j\|h_j\|_{X_{\rho_j-d_j/2}^2}
 \le 2^{25}(32/3)^4\mathfrak r_0(1+s_0/15)<5.49\cdot10^{-18},\\
 &\sum_j|\pi_j|_1
 \le 2^{14}\mathfrak r_0(1+s_0/255)<2.065\cdot10^{-25}.
\end{align*}
Here \(s_0^{2^j-1}\le s_0\) for \(j\ge1\);
the remaining geometric sums are \(1/15\) and \(1/255\).
The partial-sum estimate including the current correction
keeps the Taylor segment in graph norm below \(1/16\)
and \(|\kappa|<1\), as follows from the center norms.
The proposed next iterate lies in \eqref{eq:post-ball}
because its distance to the operator center is at most
\[
 2.677812\cdot10^{-16}+5.49\cdot10^{-18}
          +2.065\cdot10^{-25}<10^{-15}.
\]
The new residual bound then gives
\(\mathfrak r_{j+1}\le \mathfrak r_0<10^{-15}\).
This establishes both bounds at every step. Summing the
corrections in \(X_{1/16}^2\times\R^2\) gives the profile
and parameter errors in Theorem~\ref{thm:posterior},
\begin{equation}\label{eq:post-final-correction}
 \|\eta-\eta_{12}\|_{X_{1/16}^2}<6.0\cdot10^{-18},
 \ |b-b_{12}|+|\kappa-\kappa_{12}|<2.1\cdot10^{-25}.
\end{equation}
The limit solves the full equation by continuity of \(G\)
and vanishing residual.

To reconstruct the wave use Section~\ref{sec:reconstruction}.
At the \(N=12\) center,
\(\|\eta_{12}\|_{Y_0^0}<0.002157308\) and
\(\|\Lambda\eta_{12}\|_{Y_0^0}<0.002532882\).
These and \eqref{eq:post-final-correction} yield
\(\|z'-1\|_\infty<0.003\) and \(\|W-I\|<0.006\).
By \eqref{eq:speed} and the mean identity,
\[
 |C-C_{12}|
 \le 2|b-b_{12}|+
 4\|\Lambda\eta_{12}\|_{Y_0^0}\|\eta-\eta_{12}\|_{X_{1/16}^2}
 +2\|\eta-\eta_{12}\|_{X_{1/16}^2}^2
 <6.1\cdot10^{-20},
\]
and \(|\kappa-\kappa_{12}|<2.1\cdot10^{-25}\).
The exact decimal center values give the physical intervals
of Theorem~\ref{thm:posterior}.
\begin{equation}\label{eq:post-physical-values}
\begin{split}
 c^2&\in[1.70709309729153123450,\;1.70709309729153123463],\\
 \kappa&\in[0.70710256350149359464911067,\;
            0.70710256350149359464911110].
\end{split}
\end{equation}
For real profiles, \eqref{eq:physical-bohr} and
\(|e^{is}-1|\le |s|\) give
\[
 \left|\widehat{Y_*}_{e_i}-\frac{a_i}{2}\right|
 \le \|D\eta\|_\infty\,\|H\eta\|_\infty<5.5\cdot10^{-6}.
\]
The last inequality uses the two center norms above and
\eqref{eq:post-final-correction}. Joint evenness of the
physical height makes the coefficients real. Since
\(\min(A,B)/2=4.5\cdot10^{-4}\), both are positive.

To enclose their values, subtract the integrals in
\eqref{eq:physical-bohr} at the exact wave and the center.
Writing \(\Delta\eta=\eta-\eta_{12}\), the change is bounded by
\[
 \bigl(\|\eta_{12}\|_{Y_0^0}+\|\Lambda\eta_{12}\|_{Y_0^0}
      +\|\Delta\eta\|_{X_{1/16}^2}\bigr)
      \|\Delta\eta\|_{X_{1/16}^2}<2.82\cdot10^{-20}.
\]
At the center, the analytic-strip quadrature gives interval
enclosures for the two integrals. Adding the change bound and
rounding outwards yields the following intervals for the exact wave:
\begin{equation}\label{eq:post-physical-carriers}
\begin{split}
 \widehat{Y_*}_{e_1}&\in[0.00062499434447922493,\;0.00062499434447922500],\\
 \widehat{Y_*}_{e_2}&\in[0.00044999870261593157,\;0.00044999870261593164].
\end{split}
\end{equation}
The reconstruction in Section~\ref{sec:reconstruction}
then gives an Euler wave for all time. Its two nonzero carrier
coefficients generate the spatial frequency module.

\appendix
\section{An interval certificate for a finite Fourier projection}
\label{app:finite-certificate}

At \(g=1\), \(A=1/800\), \(B=9/10000\), we certify a root of
the Bernoulli equation projected onto the Fourier square
\(\Gamma_6=\{(m,n): |m|,|n|\le6\}\). Write \(z\) for the
82 complementary cosine coefficients of the jointly even,
mean-zero profile \(U\), followed by \(C,\kappa\). The
84 components of \(G_6(z)\) are the nonconstant cosine
coefficients on \(\Gamma_6\) of \(\mathcal R(U;C,\kappa)\)
from \eqref{eq:bernoulli}. The exact projected root has a
nonzero residual outside \(\Gamma_6\). The full-equation
theorem uses the two centers of Section~\ref{sec:posterior-center}.

\subsection{Certification of the finite zero}

The program takes its double-precision Newton center \(z_0\)
and approximate Jacobian inverse \(R\) as exact binary fractions.
Using Arb at 160-bit working precision, for the sup-norm box
of radius \(\beta_0=10^{-12}\) about \(z_0\), it gives
\[
 \|R G_6(z_0)\|_\infty<5.552\times10^{-13},\ %
 \sup_{\|z-z_0\|_\infty\le \beta_0}\|I-R\mathrm dG_6(z)\|_\infty<0.032109.
\]
Their sum after multiplying the second bound by $\beta_0$ is smaller than $\beta_0$. The map $z\mapsto z-RG_6(z)$ sends the box into its interior and contracts there. The Jacobian estimate also implies that $R$ is invertible, so the unique fixed point solves the exact projected equation. Three refinements, each remaining inside the original derivative box, yield a final enclosure of sup-norm radius less than $8.836\times10^{-28}$. The refined parameter enclosures imply
\begin{align*}
 C &\in[1.70709309729153123456254923,\,
         1.70709309729153123456254925],\\
 \kappa &\in[0.70710256350149359464911087,\,
              0.70710256350149359464911089].
\end{align*}

The integral coefficients and Jacobian entries are evaluated by $80\times80$ torus quadrature with a rigorous alias bound. If a periodic integrand is bounded by $S$ on the complex strip of width $\sigma$, its signed Fourier coefficient at $k$ has modulus at most $S e^{-\sigma|k|_1}$. Consequently the error in its cosine coefficient at $\ell$ from an $m\times m$ equispaced rule is at most
\[
 8 S e^{\sigma|\ell|_1}
 \frac{e^{-\sigma m}}{(1-e^{-\sigma m})^2}.
\]
The bound sums the aliases at \(\ell+mj\),
\(j\in\Z^2\setminus\{0\}\), with the factor of two for cosine
normalization. Weighted Fourier sums bound the conformal
derivatives on the width-one strip and give
\(|J-1|<0.013975\) on the original box. The program
differentiates \(\mathcal R\) and applies the same strip bound
to the Jacobian entries.

\subsection{Residual outside the projection}

The root enclosure determines all exterior cosine coefficients through cutoff sixteen via a $56\times56$ grid, with the alias estimate at width four. On that strip $|J-1|<0.609785$. The calculation first subtracts the constant and the linear Fourier multiplier, whose exterior coefficients vanish. Write \(s=\Lambda U\)
and \(v=DU\). The identities
\[
 \frac C{2J}-\frac C2+Cs
   =\frac C{2J}\bigl(3s^2-v^2+2s(s^2+v^2)\bigr),
 \ %
 J^{3/2}-1=\frac{(J-1)(J+\sqrt J+1)}{\sqrt J+1}
\]
reduce interval cancellation in the resulting quadratic and higher-order terms. Let $S$ be the width-four supremum bound for the full
Bernoulli expression $\mathcal R$. The sum of $S\lambda^{|\ell|_1}$
with $\lambda=e^{-4}$ over the union of the two exterior coordinate
conditions is at most $4S\lambda^{17}(1+\lambda)/(1-\lambda)^2$.
This controls the remaining signed tail beyond cutoff sixteen.
For aliasing of the quadrature after subtraction, use the larger
supremum bound for the expression with the finite modes removed. The certified results for the exact projected root are
\begin{align*}
 &\|P_0\mathcal R(U;C,\kappa)\|_{\ell^1}
     <2.1690\times10^{-19},\\
 &[P_0\mathcal R(U;C,\kappa)]_{\cos(7\theta_1)}
     \in[-1.013820,-1.013818]\times10^{-19}.
\end{align*}
Here \(\ell^1\) sums signed coefficients, and the second
line is in cosine normalization. The same certificate gives
\(\|U\|_{\ell^1}<0.002157308\) and
\(\|\Lambda U\|_{\ell^1}<0.002532882\).
The change to physical horizontal coordinates alters each
signed carrier coefficient by less than \(1.206260\times10^{-5}\).
This follows by applying \(|e^{is}-1|\le|s|\) to the
change-of-variables integral in \eqref{eq:physical-bohr}.
The separate FFT diagnostics use double precision.

\section{Supplementary material}
\label{app:reproducibility}

The supplementary archive contains the exact input data,
verification code, run instructions, and recorded output.
It provides exact checks of the Taylor coefficients and scalar
inequalities used in Theorem~\ref{thm:main}, and reproduces the
interval calculations for Theorem~\ref{thm:posterior} and
Appendix~\ref{app:finite-certificate}.

\end{document}